\documentclass[11pt]{amsart}
\usepackage[T1]{fontenc}
\usepackage[utf8]{inputenc}
\usepackage{lmodern}
\usepackage{amsmath,amssymb,amsthm,mathtools,mathrsfs}
\usepackage[hmargin=1.1in,vmargin=1.05in]{geometry}
\usepackage{microtype}
\usepackage[hidelinks]{hyperref}
\allowdisplaybreaks[1]
\newtheorem{theorem}{Theorem}[section]

\newtheorem{lemma}[theorem]{Lemma}
\newtheorem{corollary}[theorem]{Corollary}
\theoremstyle{definition}

\theoremstyle{remark}
\newtheorem{remark}[theorem]{Remark}
\makeatletter
\@ifundefined{subjclassname@2020}{\@namedef{subjclassname@2020}{2020 Mathematics Subject Classification}}{}
\makeatother
\author{Guangbin Ren}
\address{Department of Mathematics, University of Science and Technology of China, Hefei, China}
\email{rengb@ustc.edu.cn}
\author{Xin Zhao}
\address{Department of Mathematics, University of Science and Technology of China, Hefei, China}
\email{zx130781@mail.ustc.edu.cn}
\thanks{Corresponding author: Xin Zhao.}
\date{}
\title[A sharp quaternionic big Picard theorem]{A sharp quaternionic big Picard theorem at real singularities}
\begin{document}

\begin{abstract}
At a real essential singularity of a quaternionic slice regular function, the values not attained arbitrarily close to the singularity lie in a real affine two-plane. This lowers the previous dimension bound from three to two, and the entire plane can be exceptional. We can choose the plane to contain every value for which the ratio of its integrated count to the stem's projective characteristic has sufficiently small upper limit. After inversion at the puncture we count the zeros of the stem's complex-bilinear squared distances with full multiplicities. For any four affinely independent targets in $\mathbb R^4$, even when all four are attained, the sum of their counts is at least an absolute positive multiple of the characteristic, up to a lower-order term outside a set of radii of finite linear measure. The estimate holds for nonconstant real-symmetric entire stems and for real-symmetric holomorphic stems on an exterior disk with an essential component at infinity.
\end{abstract}

\maketitle
\enlargethispage{2pt}

\section{Introduction}

By Stoppato's Casorati--Weierstrass theorem \cite{Stoppato2012}, the image of every punctured neighborhood of a real essential singularity of a slice regular function is dense in $\mathbb H$. Which values must the function actually take arbitrarily close to the singularity?

Bisi and Winkelmann \cite{BW2020} proved that the values with finite preimage lie in a real affine hyperplane. Their proof by extension across the puncture gives the same conclusion for values whose preimages do not accumulate at the singularity. Indeed, any five such values are omitted on a common smaller punctured ball. We reduce this bound on the affine dimension from three to two.

\begin{theorem}[Big Picard theorem at a real point]\label{thm:intro-big-picard}
Let $a\in\mathbb R$ and let $f$ be slice regular on $0<|q-a|<\rho$, with an essential singularity at $a$. Put
\[
 E_a(f):=\{p\in\mathbb H:\ \exists\,s\in(0,\rho)\ \text{such that }
             f(q)\ne p\ \text{whenever }0<|q-a|<s\}.
\]
Then $E_a(f)$ is contained in a real affine two-plane.
\end{theorem}

Equality is possible, as the example in Section~\ref{sec:qualitative} shows. Four points in $\mathbb R^4$ are affinely independent precisely when they do not lie in a common affine two-plane. Thus Theorem~\ref{thm:intro-big-picard} is equivalent to the assertion that omitting four affinely independent values on a punctured ball forces a removable singularity or a pole at its real center.

For entire functions, Bisi and Winkelmann \cite{BW2020} showed that any prescribed real affine two-plane can be the entire omitted set. Ren and Zhao \cite{RZ2026} proved that four prescribed values can be omitted by a nonconstant entire slice regular function exactly when they are real-affinely dependent. Inverting the parameter at a real puncture, however, gives a stem on an exterior disk. We prove a counting estimate on both domains that applies even when none of the four values is omitted.

{\interlinepenalty=10000
If $F$ is the holomorphic stem representing the slice function and $z=x+\mathrm i y$, the complex-bilinear squared distance from $F(z)$ to $p$ vanishes precisely when the slice function takes $p$ on the sphere $\{x+Jy:J\in\mathbb H,\ J^2=-1\}$ \cite{BW2020}. Thus zeros can be counted in the complex parameter, with conjugate nonreal parameters counted separately.\par}

\begin{theorem}[Positive counting for four targets]\label{thm:intro-counting}\label{thm:counting}
Let $F$ be a holomorphic stem with values in $\mathbb C^4$ satisfying $F(\bar z)=\overline{F(z)}$. Suppose that $F$ is nonconstant and entire, or that $F$ is defined on $E_R:=\{|z|>R\}$ and has a component with an essential singularity at infinity. For $p\in\mathbb H\simeq\mathbb R^4$, put
\[
 Q_p:=(F-p)\cdot(F-p),\qquad H:=T_{[1:F]},
\]
where the dot product is complex bilinear and $H$ is the projective characteristic of the stem. Let $N_{Q_p}(0,r)$ be the integrated zero count with full complex multiplicities. On $E_R$ use the area characteristic and the zero count from a fixed inner radius $r_0>\max\{1,R\}$.

There is an absolute constant $c_*>0$, common to both domains, such that for every real-affinely independent quadruple $p_0,p_1,p_2,p_3$,
\[
 \sum_{j=0}^3N_{Q_{p_j}}(0,r)\ge c_*H(r)-o_{\mathrm{exc}}(H(r)).
\]
The error divided by $H(r)$ tends to zero outside a set of radii of finite linear measure. The error, exceptional set and starting radius may depend on the stem, the targets and the fixed inner radius.
\end{theorem}

In both settings, a common real affine two-plane contains the set
\[
 \left\{p\in\mathbb R^4:\limsup_{r\to\infty}\frac{N_{Q_p}(0,r)}{H(r)}<\frac{c_*}{4}\right\}.
\]
Indeed, for any four points in this set the sum of the ratios is eventually at most $c_*-\delta$ for some $\delta>0$. By Theorem~\ref{thm:intro-counting} the four points must be affinely dependent. At a real essential singularity $a$ we use $\zeta=(z-a)^{-1}$ to measure growth and count zeros (Corollaries~\ref{cor:puncture-counting} and~\ref{cor:low-count}). If three noncollinear values are omitted near $a$, we can choose the inner radius so that their counts vanish. Each fixed target outside their plane then accounts for the full lower bound.

Hu and Luan \cite{HL2026} prove a truncated second main theorem for meromorphic functions on $\mathbb H$. Its coefficient depends on the projective dimension of a quadratic lift, and the target hyperplanes must be in general position on its span. For the identity function in their example, take the targets $0,1,e_1,e_2$, where $e_1,e_2$ are orthogonal imaginary units. The four squared distances are
\[
 z^2,\quad (z-1)^2,\quad z^2+1,\quad z^2+1.
\]
The last two hyperplanes thus have the same restriction, although the targets are real-affinely independent. Theorem~\ref{thm:intro-counting} covers every such quadruple with full multiplicities. The equality of the last two distances lets us eliminate one of them. Our proof extends this reduction to pairs whose ratio has controlled characteristic.

The proof starts with the Gram reconstruction of Ren and Zhao \cite{RZ2026}. Write $Q_j:=Q_{p_j}$. The three differences $Q_0-Q_j$, $1\le j\le3$, determine the tangential projection of $F$ onto the complexified affine span of the targets. The remaining coordinate $\tau$ is normal to this span. Its square is a polynomial in the four squared distances,
\[
 \Delta(Q_0,Q_1,Q_2,Q_3)=\tau^2 .
\]
In the entire omission problem the distances never vanish. Ren and Zhao use the description of the Zariski closure of the resulting torus curve \cite{Noguchi1998} and a level-one truncated second main theorem \cite{NWY2008} to control its intersections with the branch divisor. On an exterior disk even a zero-free distance such as $z^2$ may have no single-valued logarithm.

For the counting theorem the distances may vanish, so the curve need no longer lie in the torus. At each step we write the distances as monomials in the current variables $U$ with meromorphic coefficients, starting with $U=(Q_0,Q_1,Q_2,Q_3)$. If $\tau\equiv0$, the Gram identity gives a relation among the monomials. Otherwise we remove the square factors of the Gram polynomial after substitution, obtaining
\[
 B(U)=a g^2,
\]
where $B$ is squarefree. The zeros and poles of $a$ come from the coefficients and the variables. They account for the simple zeros of $B(U)$. To control the multiple zeros we count the common zeros of $B(U)$ and its derivative.

Take the terms of $B(U)$ as projective coordinates. Their sum gives $B(U)$. If the terms are linearly independent, Cartan's theorem bounds the characteristic of this projective curve by the zero count of the sum and the coordinate divisors. To control the growth of $U$ itself, we also need to recover a power of each variable from the coordinate ratios and the coefficients.

If a nonzero direction were orthogonal to all differences of exponents of $B$, its terms would scale by the same factor along an exponential curve in that direction. To rule this out, fix the coefficients at a regular real point $t$ with $\tau(t)\ne0$ and start the curve at $U(t)$. The Gram polynomial starts at $\tau(t)^2>0$. In every nonzero direction at least one squared distance varies exponentially, since the four exponent vectors span the space of the current variables. The real-axis distance comparison of Ren and Zhao \cite{RZ2026} then forces a negative value of the Gram polynomial. Its change of sign forces a zero of odd order, which must come from $B$. This is impossible if all its terms scale alike.

Thus in the independent case the zero count of $B(U)$ controls the largest characteristic of the variables, up to the cost of the coefficients and the coordinate divisors. To close the estimate we seek an upper bound for this count with an arbitrarily small multiple of that characteristic and the same types of costs. We can then absorb the small multiple. A linear dependence among the terms instead yields a monomial $U^v$ of controlled height with $v\ne0$.

Such a monomial can also arise when we try to bound the multiple zeros. Theorem~\ref{thm:height-gcd} applies to two coprime nonconstant polynomials with meromorphic coefficients. It bounds either the common-zero count of their evaluations at $U$ or the height of a monomial $U^v$ with $v\ne0$. We use it for $B$ and the polynomial representing the derivative of $B(U)$ after treating the scalar and common-factor cases separately.

The common-zero bound gives the small multiple needed above. The monomial bound involves only the coefficient heights and the full zero and pole counts of $U$, up to a logarithmic error. Dividing the exponents by their greatest common divisor gives a primitive monomial. We can take it as a coordinate and absorb it into the coefficients without losing control of their heights in terms of the four original counts and the logarithmic error.

Section~\ref{sec:stems} relates values to zeros, and Section~\ref{sec:exterior} gives the Gram identity and the real distance comparison. Section~\ref{sec:counting} proves Theorem~\ref{thm:intro-counting} by descent. Section~\ref{sec:qualitative} treats low-count targets, proves Theorem~\ref{thm:intro-big-picard} and gives the examples attaining the dimension bound. Appendix~\ref{app:exterior} treats the inner boundary terms in Cartan's theorem \cite{Cartan1933}. Appendix~\ref{app:gcd} adapts the coefficient expansion of Levin and Wang \cite{LW2020} to both domains, keeping the absolute coefficient heights and the full zero and pole counts.

\section{Stem functions and quaternionic values}\label{sec:stems}

We use the stem representation to count quaternionic values on a single complex parameter plane. For the foundations of slice regular function theory, see Gentili and Struppa \cite{GS2007}.

Fix a real orthonormal quaternionic basis $e_0=1,e_1,e_2,e_3$ and identify $\mathbb H\otimes_{\mathbb R}\mathbb C$ with $\mathbb C^4$. The complex scalar imaginary unit is denoted by $\mathrm i$ and commutes with quaternionic multiplication. The dot product
\[
u\cdot v:=\sum_{\nu=0}^3u_\nu v_\nu
\]
is the complex-bilinear extension of the real Euclidean dot product. Complex conjugation acts componentwise.

Let $D\subset\mathbb C$ be invariant under conjugation, and let $F:D\to\mathbb C^4$ be holomorphic with
\[
F(\bar z)=\overline{F(z)}.
\]
Write $F(x+\mathrm i y)=A(x,y)+\mathrm i B(x,y)$, where $A,B\in\mathbb H$. On the circularization
\[
\Omega_D:=\{x+Jy:x+\mathrm i y\in D,\ J\in\mathbb S\},
\qquad \mathbb S:=\{J\in\mathbb H:J^2=-1\},
\]
it induces the left slice regular function
\[
f(x+Jy):=A(x,y)+JB(x,y).
\]
We place quaternionic coefficients to the right of each power of the variable. Both $\mathbb H$ and a punctured ball with real center are axially symmetric slice domains. On either domain the representation formula of Colombo, Gentili, Sabadini and Struppa \cite{CGSS2009} recovers $A$ and $B$ from the values at $x\pm Jy$ on one slice. Thus every left slice regular function there has a unique holomorphic stem with the symmetry above, in the sense of Ghiloni and Perotti \cite{GP2011}.

For a target $p\in\mathbb R^4\simeq\mathbb H$, define the holomorphic scalar function
\[
Q_p(z):=(F(z)-p)\cdot(F(z)-p).
\]
This converts the quaternionic value problem into a complex zero problem. Indeed, with $a=A-p$,
\[
Q_p=|a|^2-|B|^2+2\mathrm i\langle a,B\rangle_{\mathbb R}.
\]
If $Q_p=0$ and $B\ne0$, the unique solution of $A+JB=p$ belongs to $\mathbb S$, since
\[
 J=-aB^{-1},\qquad
 \operatorname{Re}J=-\frac{\langle a,B\rangle_{\mathbb R}}{|B|^2}=0,\qquad
 |J|=\frac{|a|}{|B|}=1.
\]
If $Q_p=0$ and $B=0$, the expression for $Q_p$ gives $A=p$. Conversely, $A+JB=p$ implies $|a|=|B|$ and $\langle a,B\rangle_{\mathbb R}=0$, and hence $Q_p=0$. Thus
\[
Q_p(x+\mathrm i y)=0
\quad\Longleftrightarrow\quad
f\text{ takes }p\text{ on the fiber }\{x+Jy:J\in\mathbb S\}.
\tag{2.1}\label{eq:F}
\]
This proves the correspondence of Bisi and Winkelmann \cite{BW2020}, including the real fiber $y=0$. For a real center $x_0$ the whole fiber lies at distance $|z-x_0|$ from $x_0$, since $|x+Jy-x_0|^2=(x-x_0)^2+y^2$. On the plane and on our exterior and punctured disks, $Q_p\equiv0$ would imply $F(x)=p$ on a real interval and hence $F\equiv p$ by the identity theorem. Thus for a nonconstant stem we can count the zeros of every $Q_p$.

On a ball with real center whose closure lies in the domain and whose boundary avoids preimages of $p$, the quaternionic argument principle counts each spherical quadratic factor of $f-p$ twice and each remaining linear factor once, including those on an already counted sphere \cite{Vlacci2011}. Since $Q_p$ is the stem of the slice symmetrization of $f-p$, its complex zero count in the corresponding disk is twice this total \cite{Mongodi2018}. For $f(q)=q$ on $\mathbb H$, the disk $|z|<2$ contains one double zero of $Q_0(z)=z^2$ and two simple zeros of $Q_{e_1}(z)=z^2+1$.

\section{Gram reconstruction and real distance geometry}\label{sec:exterior}

We use the Gram reconstruction and the real-axis distance comparison of Ren and Zhao \cite{RZ2026}. We first identify which positive quadruples can be realized as squared distances from one real point. A sign change along exponential curves will then allow us to detect every variable after the monomial substitutions of Section~\ref{sec:counting}.

Let $F$ be a real-symmetric holomorphic stem on $\mathbb C$ or $E_R$. Fix a real-affinely independent quadruple $A:=(p_0,p_1,p_2,p_3)$ and put
\[
Q_j:=Q_{p_j}=(F-p_j)\cdot(F-p_j),\qquad 0\le j\le3.
\tag{3.1}\label{eq:1}
\]
Write $Q:=(Q_0,Q_1,Q_2,Q_3)$.

\subsection{The Gram identity}

Translating $F$ and the targets, assume $p_0=0$. Let $P$ be the real $4\times3$ matrix with columns $p_1,p_2,p_3$, and put
\[
G:=P^{\mathsf T}P.
\]
Affine independence makes $G$ positive definite. Choose a real unit normal $n$ to $\operatorname{span}_{\mathbb R}\{p_1,p_2,p_3\}$. For $q=(q_0,q_1,q_2,q_3)\in\mathbb C^4$, the differences $q_0-q_j$ determine the tangential component of a vector with squared distances $q_j$. Define the column vector $b(q)$, the tangential projection $W(q)$ and the Gram polynomial $\Delta(q)$ by
\[
\begin{aligned}
b_j(q)&:=\frac{q_0+|p_j|^2-q_j}{2}\quad(1\le j\le3),\\
W(q)&:=PG^{-1}b(q),\qquad
\Delta(q):=q_0-b(q)^{\mathsf T}G^{-1}b(q).
\end{aligned}
\tag{3.2}\label{eq:2}
\]
We write $W_A$ and $\Delta_A$ when the targets need to be specified. The three differences
\[
 Q_0-Q_j=2p_j\cdot F-|p_j|^2\qquad(1\le j\le3)
\]
give $P^{\mathsf T}F=b(Q)$. Hence $W(Q)$ is the tangential projection of $F$. For the remaining coordinate $\tau:=F\cdot n$ we have
\[
 \tau^2=Q_0-W(Q)\cdot W(Q)=Q_0-b(Q)^{\mathsf T}G^{-1}b(Q).
\]
This proves the reconstruction formulas
\[
F=W(Q)+\tau n,\qquad \tau^2=\Delta(Q).
\tag{3.3}\label{eq:3}
\]
Conversely, for positive real $q_0,\ldots,q_3$, a real point with these squared distances exists if and only if $\Delta(q)\ge0$. Indeed, necessity follows from \eqref{eq:3}. For sufficiency put
\[
 Y:=W(q)+\sqrt{\Delta(q)}\,n .
 \tag{3.4}\label{eq:4}
\]
Then $Y\cdot Y=b(q)^{\mathsf T}G^{-1}b(q)+\Delta(q)=q_0$ and $p_j\cdot Y=b_j(q)$, giving $(Y-p_j)\cdot(Y-p_j)=q_j$ for all four targets.

\subsection{A negative value along each nonconstant exponential curve}

With three noncollinear targets there would be two normal coordinates. The sum of their squares can have simple zeros, as $1+z^2$ shows for the pair $1,z$. With four targets we have the single square in \eqref{eq:3}. After a monomial substitution we shall remove square factors from the Gram polynomial. To see which variables still occur in the remaining factors, we shall use the following consequence of the real distance comparison.

\begin{lemma}[Real-exponential distances]\label{lem:real-exponential}
Let $\Delta$ be the Gram polynomial \eqref{eq:2} of four real-affinely independent targets with $p_0=0$. Put
\[
 q_j(x):=\lambda_j e^{\beta_jx},\qquad
 \lambda_j>0,\quad\beta_j\in\mathbb R,\quad 0\le j\le3 .
\]
If some $\beta_j\ne0$, then $\Delta(q(x))<0$ for some $x\in\mathbb R$.
\end{lemma}

\begin{proof}
Suppose $\Delta(q(x))\ge0$ for every real $x$. By \eqref{eq:4}, the distances $r_j(x):=\sqrt{q_j(x)}$ are realized at a single real point for each $x$. Hence
\[
 |r_i(x)-r_k(x)|\le |p_i-p_k|\le r_i(x)+r_k(x).
 \tag{3.5}\label{eq:5}
\]
Choose $k$ with $\beta_k\ne0$ and take the ray on which $r_k(x)\to\infty$. The first inequality gives
\[
 \frac{r_i(x)}{r_k(x)}
 =\sqrt{\frac{\lambda_i}{\lambda_k}}\,e^{(\beta_i-\beta_k)x/2}
 \longrightarrow1 .
 \tag{3.6}\label{eq:6}
\]
Thus $r_i=r_k$ for every $i$. On the opposite ray all distances tend to zero, contrary to the second inequality in \eqref{eq:5} for $i\ne k$.
\end{proof}

\section{Four-point counting by descent}\label{sec:counting}

We first prove an estimate with a logarithmic error. Its main coefficient will be uniform even when the targets approach affine dependence. The key is to express the four distances in successively fewer variables, keeping their zero and pole counts under control. Throughout this section $F$ is a nonconstant real-symmetric holomorphic stem on $\Omega=\mathbb C$ or $\Omega=E_R$, and $A=(p_0,p_1,p_2,p_3)$ is real-affinely independent. We use the translation $p_0=0$ and \eqref{eq:3}.

\subsection{Counting conventions and estimates}

On $\mathbb C$, use the usual scalar and projective Nevanlinna characteristics and full zero counts, including the origin. On $E_R$, fix $r_0>\max\{1,R\}$ and set
\[
 T(r,h):=m(r,h)+N_h(\infty,r),\qquad
 m(r,h):=\frac1{2\pi}\int_0^{2\pi}\log^+|h(re^{i\theta})|\,d\theta .
\]
The exterior projective characteristic is the area characteristic
\[
 T^E_{[1:F]}(r):=
 \int_{r_0}^{r}\frac{dt}{t}
 \int_{r_0<|z|<t}\frac{\Delta_z\log\lVert(1,F(z))\rVert}{2\pi}\,dA(z),
\]
where $\Delta_z$ is the planar Laplacian and $dA$ is planar area measure. Let $A_F(r)$ denote the circular mean of $\log\lVert(1,F)\rVert$ on $|z|=r$. Green's formula gives
\[
 T^E_{[1:F]}(r)=A_F(r)-A_F(r_0)-r_0A_F'(r_0)\log(r/r_0).
\]
Appendix~\ref{app:exterior} extends this normalization to arbitrary projective curves by reduced lifts. In formulas common to the two domains, suppress the domain superscript and write
\[
 H(r):=T_{[1:F]}(r),\qquad
 M(r):=\max_{0\le j\le3}T(r,Q_{p_j}),\qquad
 E(r):=\sum_{j=0}^3N_{Q_{p_j}}(0,r).
 \tag{4.1}\label{eq:1.1}
\]
The scalar counts retain full complex multiplicities. On the plane, a zero $a\ne0$ contributes $\operatorname{ord}_a(g)\log(r/|a|)$, and the origin contributes $\max\{0,\operatorname{ord}_0 g\}\log r$. On the exterior domain the convention is
\[
 N_g(0,r):=
 \sum_{\substack{r_0<|a|<r\\g(a)=0}}\operatorname{ord}_a(g)\log\frac r{|a|},
\]
with the analogous convention for poles. We sometimes suppress $r$, writing $N_g(0)$ and $N_g(\infty)$. Write $\operatorname{ord}_z^\pm g:=\max\{0,\pm\operatorname{ord}_z g\}$ for the zero and pole orders, respectively.

The Jensen formulas of Altavilla and Bisi \cite{AB2019} and Perotti \cite{Perotti2020} use surface means on three-spheres. Bisi and Winkelmann \cite{BW2021} average the complex Jensen formula on slice circles over the imaginary units. Here the mean is taken on a single complex parameter circle. With the complex counts in \eqref{eq:1.1}, the conclusion of Theorem~\ref{thm:intro-counting} reads
\[
 E(r)\ge c_*H(r)-o_{\mathrm{exc}}(H(r)).
 \tag{4.2}\label{eq:1.2}
\]
The next bounds also apply on an exterior disk when the stem is meromorphic at infinity.

\begin{theorem}[Four-distance estimates with logarithmic error]\label{thm:log-counting}
Let $F:\Omega\to\mathbb C^4$ be a nonconstant real-symmetric holomorphic stem on $\Omega=\mathbb C$ or $\Omega=E_R:=\{|z|>R\}$. Fix a real-affinely independent quadruple $A=(p_0,p_1,p_2,p_3)$ in $\mathbb R^4$. Use the complex-bilinear dot product to form $Q_{p_j}:=(F-p_j)\cdot(F-p_j)$. On $E_R$ use the area characteristic and take all counts from a common inner radius $r_0>\max\{1,R\}$. Put
\[
 H:=T_{[1:F]},\qquad E:=\sum_{j=0}^3 N_{Q_{p_j}}(0,r),\qquad
 M:=\max_{0\le j\le3}T(r,Q_{p_j}),
\]
where the zeros are counted with full multiplicities. Set
\[
 \mathcal S(r):=\log^+\max\{1,M(r)\}+\log r+1.
 \tag{4.3}\label{eq:1.3}
\]
There are absolute constants $C_0,C_1,C_2>0$ such that
\begin{align}
 H(r)&\le C_1E(r)+C_2\mathcal S(r)+O_{A,F}(1)
 &&(\Omega=\mathbb C),\tag{4.4}\label{eq:1.4}\\*
 H(r)&\le C_0E(r)+K_{A,F,r_0}\mathcal S(r)
 &&(\Omega=E_R),\tag{4.5}\label{eq:1.4E}
\end{align}
for all sufficiently large radii outside a set of finite linear measure. The exceptional set and starting radius may depend on $F$ and $A$, and on $r_0$ in the exterior case. The finite constant $K_{A,F,r_0}$ has the same permissible dependence.
\end{theorem}

We prove Theorem~\ref{thm:log-counting} in Sections~\ref{sec:coefficient-heights}--\ref{sec:cartan-end}. Section~\ref{sec:complete} then gives Theorem~\ref{thm:intro-counting}.

\subsection{Heights and divisors in the descent}\label{sec:coefficient-heights}

In the identity example of the introduction, $Q_2/Q_3=1$ lets us eliminate $Q_2$. More generally, writing $Q_2=(Q_2/Q_3)Q_3$ replaces a variable by a meromorphic coefficient. Any term proportional to the largest characteristic in the estimate for $T(r,Q_2/Q_3)$ would enter the coefficient height at the next step.

A constant denoted by $C_{\rm struct}$ depends only on the ranks, degree and support bounds, matrix sizes and previously fixed precision parameters. Constants multiplying coefficient heights or full divisor counts have this dependence. We use the subscript $\mathrm{dep}$ for constants in additive errors that may also depend on the functions, coefficients, fixed forms, initial values and inner boundary fluxes.

Let $\mathscr B_\Omega(r)$ denote an error bounded by $O_{\rm dep}(1)$ on the plane and by $O_{\rm dep}(\log r+1)$ on the exterior domain. For $S\ge\log r+1$, write
\[
 \mathscr R_\Omega(S):=
 \begin{cases}
 C_{\rm struct}S+O_{\rm dep}(1),&\Omega=\mathbb C,\\
 O_{\rm dep}(S),&\Omega=E_R.
 \end{cases}
\]
These symbols denote nonnegative error bounds whose constants may change from line to line.

For a tuple $U=(U_1,\ldots,U_\rho)$ of nonzero meromorphic functions on $\Omega$ and a Laurent polynomial $P=\sum_v p_vX^v$, put
\[
 M_U:=\max_\alpha T(r,U_\alpha),\qquad
 \mathcal E_U:=\sum_{\alpha=1}^{\rho}
 \bigl(N_{U_\alpha}(0,r)+N_{U_\alpha}(\infty,r)\bigr),\qquad
 \mathfrak h(P):=\sum_{p_v\not\equiv0}T(r,p_v).
\]
For $v\in\mathbb Z^\rho$ write $U^v:=\prod_\alpha U_\alpha^{v_\alpha}$, allowing negative exponents. We compute $\mathfrak h(P)$ from the original coefficients, before dividing by any common scalar. We write $N_{\gcd}(f,g;r)$ for the integrated common-zero count of two meromorphic functions $f,g\not\equiv0$, with the smaller zero order at each common zero.

A formally nonzero Laurent relation among the $U_\alpha$ gives a monomial of controlled height by \eqref{eq:B.7}. Theorem~\ref{thm:height-gcd} applies on either domain to arbitrary meromorphic coordinates $U_\alpha\not\equiv0$ and two coprime nonconstant polynomials $P_1,P_2$ of bounded degree with meromorphic coefficients.
It bounds either $N_{\gcd}(P_1(U),P_2(U);r)$ with an arbitrarily small term $\varepsilon M_U$ or $T(r,U^v)$ for a fixed bounded nonzero integer vector $v$ without this term.
If either evaluation vanishes identically, the second bound holds. In both bounds the remaining terms are at most
\[
 C_{\rm struct}\bigl(\mathfrak h(P_1)+\mathfrak h(P_2)+\mathcal E_U\bigr)+\mathscr R_\Omega(S_U),
\]
where $S_U:=\log(1+M_U)+\log r+1$. In the first case we will absorb $\varepsilon M_U$ in an estimate for $M_U$ itself. In the second we can eliminate a variable without introducing this term into the coefficient heights.

For $a\not\equiv0$ meromorphic, a reduced lift $g$ of a projective curve, and fixed linear forms with $L_0(g)\not\equiv0$, Appendix~\ref{app:exterior} gives
\[
 \begin{aligned}
 T(r,1/a)&\le T(r,a)+\mathscr B_\Omega(r),\\
 N_a(0,r)+N_a(\infty,r)&\le2T(r,a)+\mathscr B_\Omega(r),\\
 T\bigl(r,L_i(g)/L_0(g)\bigr)&\le T_{[g]}(r)+\mathscr B_\Omega(r).
 \end{aligned}
\]
In particular, a bounded number of rational operations introduces only structural factors in the height bounds. The inner boundary contributes an additive error.

\subsection{Proof of Theorem~\ref{thm:log-counting} by descent}\label{sec:descent}

The map $W_A$ is affine linear and $\Delta_A$ has degree at most two. By \eqref{eq:3}, the component of $F$ normal to the target span has modulus $|\tau|=\sqrt{|\Delta_A(Q)|}$. Together with the definition of the distances, this gives a constant $K_A$ such that
\[
 1+\|F\|\le K_A(1+\|Q\|),\qquad
 1+|Q_j|\le K_A(1+\|F\|)^2.
\]
In the first inequality the logarithm of $1+\|Q\|$ is bounded by $\sum_j\log^+|Q_j|+O(1)$. Taking circular means of the logarithms and subtracting the inner flux in the exterior case gives
\[
 H\le4M+\mathscr B_\Omega(r),\qquad
 M\le2H+\mathscr B_\Omega(r).
 \tag{4.6}\label{eq:3.1}
\]
The inverse Gram matrix contributes only a fixed additive logarithm. Translation of $F$ has the same type of boundary error, so the normalization $p_0=0$ does not change either principal coefficient.

Initially $U=(Q_{p_0},\ldots,Q_{p_3})$, the four coefficients $a_j$ are one, and the exponent rows form the standard basis of $\mathbb Z^4$. After a change of variables we will use the same representation with fewer variables. At positive rank it has the form
\[
 Q_{p_j}=a_jU^{m_j},\qquad
 m_j\in\mathbb Z^\rho,\quad |m_j|_\infty\le L,\qquad
 \operatorname{span}_{\mathbb R}\{m_0,m_1,m_2,m_3\}=\mathbb R^\rho,
 \tag{4.7}\label{eq:3.2}
\]
where $1\le\rho\le4$. Each $a_j$ and $U_\alpha$ is a monomial with integer exponents in the four original distances. All these functions are real-symmetric and positive at real points avoiding their zeros and poles. Put
\[
 \mathcal C:=\sum_{j=0}^3T(r,a_j),\qquad
 \mathcal R:=\mathcal C+\mathcal E_U.
 \tag{4.8}\label{eq:3.3}
\]
For each representation we claim that one of the following bounds holds at all sufficiently large radii outside a set of finite linear measure. Either
\[
 M_U\le C_{\rho,L}\mathcal R+\mathscr R_\Omega(\mathcal S),
 \tag{4.9}\label{eq:3.4}
\]
or there is a fixed $0\ne v\in\mathbb Z^\rho$, bounded in terms of $\rho,L$ alone, such that
\[
 T(r,U^v)\le C_{\rho,L}\mathcal R+\mathscr R_\Omega(\mathcal S).
 \tag{4.10}\label{eq:3.5}
\]
In \eqref{eq:3.4} we control the heights of all the variables. In \eqref{eq:3.5} we can eliminate one variable because its contribution to the coefficients is controlled independently of $M_U$ apart from the logarithmic error. We first show how these alternatives prove the theorem.

Initially $\mathcal C=0$ and $\mathcal E_U=E$. Suppose \eqref{eq:3.5} holds. To make the controlled monomial a coordinate in an invertible integer change of variables, first remove the common factor of its exponents. Write
\[
 v=kw,\qquad k\ge1,\quad w\ \text{primitive},\qquad
 \eta:=U^w,\qquad T(r,U^v)=kT(r,\eta).
\]
Complete $w$ to the first row of a unimodular integer matrix $S$. There are only finitely many possible $w$, so fixing one completion for each bounds the entries of both $S$ and $S^{-1}$ in terms of $\rho,L$ alone.

Let $(\eta,V_1,\ldots,V_{\rho-1})$ be the monomials with exponent rows given by $S$. Then
\[
 (k_j,m'_j):=m_jS^{-1},\qquad
 Q_{p_j}=a'_jV^{m'_j},\qquad a'_j:=a_j\eta^{k_j}.
\]
Projection onto the last $\rho-1$ coordinates preserves the spanning condition at the new rank. All the functions are still monomials with integer exponents in the original distances, so their real symmetry and positivity at regular real points are preserved. Write $\mathcal C':=\sum_{j=0}^3T(r,a'_j)$. The bound for $\eta$ and the orders of the monomials give
\[
 \mathcal C'\le C(\mathcal C+\mathcal E_U)+\mathscr R_\Omega(\mathcal S),
 \qquad
 \mathcal E_V\le C\mathcal E_U .
 \tag{4.11}\label{eq:5.1}
\]
Indeed, for negative powers we use $T(r,h^{-k})=kT(r,1/h)\le kT(r,h)+k\mathscr B_\Omega(r)$, and at each point the order of a monomial is the corresponding integer combination of the orders.

There are at most four reductions. Iterating \eqref{eq:5.1} gives the first two bounds below. To recover $M$ at any rank we use \eqref{eq:3.2} directly.
\[
 \begin{aligned}
  \mathcal C&\le CE+\mathscr R_\Omega(\mathcal S),&
  \mathcal E_U&\le CE,\\
  M&\le\mathcal C+\rho L M_U+\mathscr B_\Omega(r).
 \end{aligned}
 \tag{4.12}\label{eq:5.2}
\]
At rank zero the variable term is absent. Thus \eqref{eq:3.4} at any positive rank, or $Q_{p_j}=a_j$ at rank zero, bounds $M$ and then $H$ by \eqref{eq:3.1}. The exponent bounds at each step depend only on the previous rank and exponent bound, starting with $(4,1)$. This gives absolute coefficients of $E$ on both domains and of $\mathcal S$ on the plane. On the exterior disk the inner boundary terms enter the coefficient of $\mathcal S$.

\subsection{The odd factors of the Gram polynomial and their support}\label{sec:rank-support}

It remains to prove \eqref{eq:3.4} or \eqref{eq:3.5} at a fixed positive rank. We shall apply Cartan's theorem to a sum of monomials. We need both a restriction on the zeros of the sum and enough independent ratios of its terms to recover the variables. To obtain the first property, form the Laurent polynomial
\[
 D(z,X):=\Delta_A(a_0X^{m_0},\ldots,a_3X^{m_3}),\qquad D(U)=\tau^2.
\]
Each coefficient is a sum of at most fifteen fixed constants times monomials in the $a_j$, so
\[
 \mathfrak h(D)\le C\mathcal C+\mathscr B_\Omega(r).
 \tag{4.13}\label{eq:3.6}
\]
We collect like terms and discard zero coefficients.

For a real $t$ avoiding the zeros and poles of the $a_j$ and $U_\alpha$, let $D_t$ denote specialization at $t$. Test $D_t$ along the curve
\[
 X(x):=U(t)e^{\gamma x},\qquad x\in\mathbb R,\quad
 0\ne\gamma\in\mathbb R^\rho ,
\]
where the product is componentwise. By \eqref{eq:3.2},
\[
 D_t(X(x))=\Delta_A\bigl((Q_j(t)e^{(m_j\cdot\gamma)x})_{j=0}^3\bigr).
\]
All $Q_j(t)$ are positive and at least one $m_j\cdot\gamma$ is nonzero. Lemma~\ref{lem:real-exponential} gives a negative value on every such curve. In particular, $D$ is nonzero as a Laurent polynomial.

Since each $U_\alpha$ is a fixed monomial in the original distances, \eqref{eq:A.4} and its plane version give
\[
 M_U\le C_{\rm dep}(M+\log r+1),\qquad
 S_U\le C_{\rm struct}\mathcal S+O_{\rm dep}(1).
\]
Thus if $D(U)=\tau^2\equiv0$, the nonzero relation $D(U)=0$ gives \eqref{eq:3.5} by \eqref{eq:3.6} and \eqref{eq:B.7}. Henceforth suppose $\tau\not\equiv0$.

For each $\alpha$, let $\ell_\alpha$ be the least $\alpha$-th exponent in the support of $D$. Each exponent of $D$ lies in $[-2L,2L]^\rho$, so $|\ell_\alpha|\le 2L$. The polynomial $X^{-\ell}D$ has no coordinate factor. Factoring it over the meromorphic function field and grouping irreducible factors by multiplicity gives
\[
 D=cX^\ell D_2^2B.
 \tag{4.14}\label{eq:3.7}
\]
Here $B$ is the squarefree product of the noncoordinate factors of odd multiplicity. Different factors can vanish at the same point after evaluation. The parity information applies to their product,
\[
 \operatorname{ord}_z B(U)\equiv\operatorname{ord}_z(cU^\ell)\pmod 2.
\]
We take $D_2,B$ monic in a fixed multiplicative monomial order. The shifted exponents lie in $[0,4L]^\rho$, giving total degree at most $4\rho L$.

\smallskip
\noindent\textit{Heights of the factors.} We need
\[
 \mathfrak h(B)+\mathfrak h(D_2)+T(r,c)
 \le C_{\rho,L}\mathcal C+\mathscr B_\Omega(r).
 \tag{4.15}\label{eq:3.8}
\]
For a polynomial $P$, let $[P]$ be the projective curve of its coefficients and let $\nu_z(P)$ denote their minimum order at $z$. For a factorization $P=P_1P_2$ we have
\[
 \nu_z(P)=\nu_z(P_1)+\nu_z(P_2).
\]
Indeed, after removing the minimum order in each factor, the two polynomials specialize to nonzero polynomials, as does their product. Moreover, on the product of the two unit coefficient spheres, the norm of the product has a positive minimum and a finite maximum. For coefficient vectors $g_1,g_2$ of bounded degree this gives
\[
 c_{\rho,d}\lVert g_1\rVert\lVert g_2\rVert
 \le\lVert g_1g_2\rVert
 \le C_{\rho,d}\lVert g_1\rVert\lVert g_2\rVert .
\]
Here $g_1g_2$ denotes the coefficient vector of the product. Taking logarithmic means and subtracting the signed counts of the minimum orders by \eqref{eq:signed-lift} gives
\[
 |T_{[P]}-T_{[P_1]}-T_{[P_2]}|\le\mathscr B_\Omega(r).
\]
To compare $T_{[P]}$ with the absolute coefficient height, write $p=(p_v)_v$ for the nonzero coefficients of $P$. In \eqref{eq:signed-lift} we have
\[
 \langle\log\|p\|\rangle\le\sum_v m(r,p_v)+O(1),\qquad
 -N(\nu(P);r)\le\sum_v N_{p_v}(\infty,r).
\]
Indeed, the negative part of the minimum order is at most the sum of the pole orders. Thus $T_{[P_1]}\le T_{[P]}+\mathscr B_\Omega(r)\le\mathfrak h(P)+\mathscr B_\Omega(r)$. Normalize $P_1$ by a nonzero coefficient $p_*$. Its other normalized coefficients are projective coordinate ratios, so
\[
 \mathfrak h(P_1/p_*)\le C_{\rho,d}\mathfrak h(P)+\mathscr B_\Omega(r).
 \tag{4.16}\label{eq:3.9}
\]
Here $d$ bounds the degree of $P$. Apply this to the monic factors $B,D_2$ of $X^{-\ell}D$. The scalar $c$ is the leading coefficient of $X^{-\ell}D$ itself. This proves \eqref{eq:3.8} by \eqref{eq:3.6}.

\smallskip
\noindent\textit{Recovering the variables.}
The ratios of the terms of $B$ involve only differences of exponents. We show that these differences span $\mathbb R^\rho$ by forcing $B$ to vanish along each of the exponential curves above.

Choose a regular real $t$ as before, now also requiring $\tau(t)\ne0$ and avoiding the zeros and poles of the nonzero coefficients in \eqref{eq:3.7}. Only finitely many discrete sets are excluded. For each $\gamma\ne0$ the curve starting at the actual value $U(t)$ satisfies
\[
 D_t(X(0))=\tau(t)^2>0,\qquad D_t(X(x_0))<0
 \quad\text{for some }x_0\in\mathbb R
\]
by the square identity and Lemma~\ref{lem:real-exponential}. Hence the real analytic function $x\mapsto D_t(X(x))$ has a zero of odd order between $0$ and $x_0$. In \eqref{eq:3.7} the factor $c(t)X(x)^\ell$ never vanishes and the square contributes only even orders. Thus $B_t(X(x))$ has a zero of odd order.

If the support differences failed to span, we could choose $\gamma\ne0$ perpendicular to all of them. Then $v\cdot\gamma=\beta$ is independent of $v\in\operatorname{supp}B$, so
\[
 B_t(X(x))=B_t(U(t))e^{\beta x}.
\]
This never vanishes since $D_t(U(t))>0$, a contradiction. In particular, $B$ is nonconstant.

Write $B$ as a sum over its support $\mathcal I$ and use the evaluated terms $h_v$ as projective coordinates,
\[
 B=\sum_{v\in\mathcal I}b_vX^v,\qquad
 h_v:=b_vU^v,\qquad \Phi:=[h_v]_{v\in\mathcal I}.
\]
Choose independent support differences $v_k-w_k$, $1\le k\le\rho$, as rows of an integer matrix $\Gamma$. The corresponding ratios and the identity $\operatorname{adj}(\Gamma)\Gamma=(\det \Gamma)I$ give
\[
 U^{v_k-w_k}=\frac{b_{w_k}}{b_{v_k}}\frac{h_{v_k}}{h_{w_k}},
 \qquad U_\alpha^{\det \Gamma}=\prod_{k=1}^\rho
       (U^{v_k-w_k})^{\operatorname{adj}(\Gamma)_{\alpha k}} .
\]
Here we only need to recover a power of each variable, so $|\det\Gamma|\ge1$ suffices. Since the support of $B$ is bounded in terms of $\rho,L$, the adjugate entries are bounded in terms of the same parameters. The coordinate-ratio estimate now yields
\[
 M_U\le C_L\bigl(T_\Phi+\mathfrak h(B)\bigr)+\mathscr B_\Omega(r).
 \tag{4.17}\label{eq:4.1}
\]
Fix $C_L$ in \eqref{eq:4.1} before choosing the precision of the common-zero estimate. A constant linear dependence among the $h_v$ gives \eqref{eq:3.5} by \eqref{eq:B.7} and \eqref{eq:3.8}. We may therefore assume that $\Phi$ is linearly nondegenerate.

\subsection{The sum of the coordinates and the end of the descent}\label{sec:cartan-end}

The ratios in \eqref{eq:4.1} recover the variables. The sum of the same coordinates is $B(U)$, whose zeros are constrained by the square in \eqref{eq:3.7}. We first show how an upper bound for the number of these zeros will control $M_U$.

\smallskip
\noindent\textit{Cartan's estimate for a sum of monomials.}
The following calculation applies to any tuple $U$ of $\rho\ge1$ nonzero meromorphic functions on either domain, as needed also in Appendix~\ref{app:gcd}. Let $t_i=c_iU^{n_i}$, $1\le i\le s$, be linearly independent over $\mathbb C$, where $s\ge2$, the $c_i$ are nonzero meromorphic functions and $|n_i|_1\le b$ for $n_i\in\mathbb Z^\rho$. Write $h:=\sum_i t_i$ and $\Xi:=[t_1:\cdots:t_s]$. The coordinate hyperplanes and their sum are in general position, with $q-n-1=1$ in \eqref{eq:A.28}. At a point put $w_i:=\operatorname{ord}t_i$ and $\mu:=\min_i w_i$. Removing the common order $\mu$ from the coordinates and their sum gives
\[
 \sum_i(w_i-\mu)+(\operatorname{ord}h-\mu)
 \le \operatorname{ord}^+h+(s+2)\sum_i|w_i|.
\]
Each $|w_i|$ is at most $|\operatorname{ord}c_i|+b\sum_\alpha|\operatorname{ord}U_\alpha|$. The coordinate ratios give
$T_\Xi=O_{\rm dep}(1+M_U+\sum_i T(r,c_i)+\log r)$
by \eqref{eq:A.20} and its plane version. Using \eqref{eq:A.38} with $X=\sum_iT(r,c_i)$ and $Y=M_U$ for the logarithmic error, and dropping the nonpositive Wronskian term, we obtain
\[
 T_\Xi\le_{\rm exc}N_h(0)+C_{s,b,\rho}
 \left(\sum_iT(r,c_i)+\mathcal E_U\right)+\mathscr R_\Omega(S_U).
 \tag{4.18}\label{eq:sum-bound}
\]

Returning to the descent, apply \eqref{eq:sum-bound} to the $h_v$ with $f:=B(U)=\sum_v h_v$. By \eqref{eq:3.8} and the comparison of $S_U$ with $\mathcal S$,
\[
 T_\Phi\le_{\rm exc}N_f(0)+C_{\rho,L}\mathcal R+
 \mathscr R_\Omega(\mathcal S).
 \tag{4.19}\label{eq:4.6}
\]
In view of \eqref{eq:4.1}, it now suffices to bound $N_f(0)$ by the same error terms and a multiple of $M_U$ strictly smaller than $1/C_L$, unless we find a monomial as in \eqref{eq:3.5}. The square identity controls simple zeros. To count multiple zeros we differentiate.

\smallskip
\noindent\textit{Differentiation and common zeros.}
To differentiate $f$, use the derivation $\mathscr D_U$ on Laurent polynomials with meromorphic coefficients given on each term by
\[
 \mathscr D_U(bX^v):=
 \left(b'+b\sum_\alpha v_\alpha\frac{U_\alpha'}{U_\alpha}\right)X^v.
\]
The chain rule gives $f'=(\mathscr D_UB)(U)$. Since $\tau\not\equiv0$, \eqref{eq:3.7} implies $D_2(U)\not\equiv0$ and $f\not\equiv0$.

With $b=b_v$ the derivative estimates of Appendix~\ref{app:exterior} give
\[
 \begin{aligned}
 T(r,U_\alpha'/U_\alpha)
 &\le\overline N_{U_\alpha}(0)+\overline N_{U_\alpha}(\infty)
       +\mathscr R_\Omega(\mathcal S),\\
 T(r,b')&\le3T(r,b)+\mathscr R_\Omega(\mathcal S),
 \end{aligned}
\]
where a bar denotes truncation at one. Indeed, $T(r,b)$ is bounded by \eqref{eq:3.8}, and both $U_\alpha$ and $a_j$ are fixed monomials in the original distances. Thus the characteristics inside the logarithms are $O_{\rm dep}(M+\log r+1)$. It follows that
\[
 \mathfrak h(\mathscr D_UB)
 \le C_{\rho,L}\mathcal R+\mathscr R_\Omega(\mathcal S).
 \tag{4.20}\label{eq:4.2}
\]

Squarefreeness alone does not ensure coprimality with $\mathscr D_UB$, since $\mathscr D_U$ preserves the exponent of each term it does not annihilate. A common factor, however, gives precisely the monomial needed for descent. Indeed, let $P$ be a monic irreducible common factor. Write $B=PB_1$. Squarefreeness gives $P\nmid B_1$, so the product rule gives $P\mid\mathscr D_UP$. Comparison of degrees gives $\mathscr D_UP=bP$ for a meromorphic scalar $b$. Since $P$ has no coordinate factor, it contains two distinct terms $c_vX^v,c_wX^w$. Thus
\[
 (c_vU^v)'=b\,c_vU^v,\qquad (c_wU^w)'=b\,c_wU^w,
 \qquad
 \left(\frac{c_v}{c_w}U^{v-w}\right)'=0.
\]
Hence $U^{v-w}$ is a nonzero constant times $c_w/c_v$. Applying \eqref{eq:3.9} to the monic factor $P$ of $B$ and using \eqref{eq:3.8} gives
\[
 T(r,U^{v-w})\le T(r,c_w/c_v)+O(1)
 \le C_{\rho,L}\mathcal C+\mathscr B_\Omega(r).
\]
This proves \eqref{eq:3.5} with exponent $v-w$.

If $\mathscr D_UB$ is a scalar, every term $b_vX^v$ of $B$ with $v\ne0$ satisfies $(b_vU^v)'=0$. Any such term gives \eqref{eq:3.5} by the same coefficient bound.

It remains to consider coprime nonconstant $B,\mathscr D_UB$. Apply Theorem~\ref{thm:height-gcd} with $\varepsilon:=1/(4C_L)$, so its exponent bound depends only on $\rho,L$. The theorem uses the actual coefficient heights. We substitute \eqref{eq:4.2} only on the common set of good radii. If $f'\equiv0$ we obtain \eqref{eq:3.5}. Otherwise we obtain either \eqref{eq:3.5} or
\[
 N_{\gcd}(f,f')\le\varepsilon M_U+
 C_{\rho,L,\varepsilon}\mathcal R+\mathscr R_\Omega(\mathcal S).
 \tag{4.21}\label{eq:4.3}
\]
It remains to treat the case of \eqref{eq:4.3} and $f'\not\equiv0$.

\smallskip
\noindent\textit{The square identity and zero multiplicities.}
By \eqref{eq:3.7},
\[
 a:=c^{-1}U^{-\ell},\qquad g:=\tau/D_2(U),\qquad f=ag^2.
\]
At each point $\operatorname{ord}a=-\operatorname{ord}c-\sum_\alpha\ell_\alpha\operatorname{ord}U_\alpha$. Using $|\ell_\alpha|\le 2L$ from \eqref{eq:3.7} and the height of $c$ in \eqref{eq:3.8}, we obtain
\[
 N_a(0)+N_a(\infty)
 \le C_{\rho,L}\mathcal R+\mathscr B_\Omega(r).
 \tag{4.22}\label{eq:4.4}
\]
At a zero of $f$ of order $\nu\ge2$, the common zero order of $f,f'$ is $\nu-1$ and $\nu\le2(\nu-1)$. At a simple zero, $\operatorname{ord}a$ is odd and hence nonzero. Integration with either counting convention gives
\[
 \begin{aligned}
 N_f(0)&\le2N_{\gcd}(f,f')+N_a(0)+N_a(\infty)\\
 &\le2\varepsilon M_U+
 C_{\rho,L,\varepsilon}\mathcal R+\mathscr R_\Omega(\mathcal S).
 \end{aligned}
 \tag{4.23}\label{eq:4.5}
\]
Thus even at zeros or poles of $D_2(U)$ there is no separate contribution to estimate.

Combining the bound for $N_f(0)$ with \eqref{eq:4.6} and then \eqref{eq:4.1} gives
\[
 M_U\le2C_L\varepsilon M_U+
 C_{\rho,L,\varepsilon}\mathcal R+\mathscr R_\Omega(\mathcal S).
\]
Since $2C_L\varepsilon=1/2$, absorb the first term on the right. This gives \eqref{eq:3.4}, completing the alternatives used in Section~\ref{sec:descent}. Only finitely many exceptional sets occur. Restoring an original exterior inner radius after an enlargement changes the divisor counts and the area characteristic by $O_{\rm dep}(\log r)$, the contribution of a fixed compact annulus. This is covered by \eqref{eq:1.4E} and completes the proof of Theorem~\ref{thm:log-counting}.

\subsection{Proof of Theorem~\ref{thm:intro-counting}}\label{sec:complete}

The logarithmic error can be of the same order as $H$ for a polynomial stem. We therefore count the zeros of its four squared distances directly.

First consider a polynomial stem $F$ of degree $d>0$ on the plane. Its leading vector is real and nonzero by reflection symmetry, so the leading coefficient of each $Q_p$ is the squared norm of this vector. Each distance therefore has degree $2d$, and
\[
 H(r)=d\log r+O_F(1),\qquad
 E(r)=8d\log r+O_{A,F}(1).
 \tag{4.24}\label{eq:6.1}
\]
This proves \eqref{eq:1.2} in this case for every $c_*\le1$. In all remaining cases of Theorem~\ref{thm:intro-counting}, some component has an essential singularity at infinity.

A holomorphic exterior scalar function $h$ essential at infinity has the Laurent decomposition
\[
 h(\zeta)=g(\zeta)+b(1/\zeta),
\]
where $g$ is transcendental entire and $b$ is holomorphic near zero with $b(0)=0$. The second term is bounded for large $|\zeta|$, so
$|m(r,h)-m(r,g)|\le C_h$.
For every nonzero Taylor coefficient $a_n$ of $g$, Cauchy's estimate and the Poisson majorant on the disk of radius $2r$ give
\[
 n\log r+\log|a_n|
 \le\log\max_{|z|=r}|g(z)|\le3m(2r,g).
 \tag{4.25}\label{eq:6.2}
\]
The last inequality uses the bound $3$ for that Poisson kernel on $|z|\le r$, applied to the subharmonic function $\log|g|$. Replacing $r$ by $r/2$ gives $\liminf_{r\to\infty}m(r,h)/\log r\ge n/3$. Since such $n$ are unbounded,
\[
 \frac{m(r,h)}{\log r}\longrightarrow\infty
 \qquad(r\to\infty).
 \tag{4.26}\label{eq:6.3}
\]
The same proof with $b=0$ applies to a transcendental entire function.

If $F$ has an essential component in either domain, its scalar characteristic is at most $H+\mathscr B_\Omega(r)$ by the projective coordinate comparison. We obtain the first limit from \eqref{eq:6.3} and the second from the first and the bound $M\le2H+\mathscr B_\Omega(r)$ in \eqref{eq:3.1}.
\[
 \frac{H(r)}{\log r}\longrightarrow\infty,\qquad \frac{\mathcal S(r)}{H(r)}\longrightarrow0.
 \tag{4.27}\label{eq:6.4}
\]
Thus \eqref{eq:1.4} or \eqref{eq:1.4E} proves \eqref{eq:1.2} with coefficient $C_1^{-1}$ or $C_0^{-1}$, respectively. On the exterior domain, $K_{A,F,r_0}$ is fixed as $r\to\infty$.

Taking $c_*:=\min\{1,C_1^{-1},C_0^{-1}\}$ gives Theorem~\ref{thm:intro-counting} on both domains.

\begin{remark}[The exterior essential-growth hypothesis]
Return to the identity example of the introduction, now on $E_R$. With $F(\zeta)=(\zeta,0,0,0)$ and targets $0,e_0,e_1,e_2$, every zero of the four squared distances lies in $|\zeta|\le1$. Thus $E(r)=0$ for $r_0>1$, whereas $A_F(r)=\frac12\log(1+r^2)$ gives
\[
 H(r)=\frac{1}{1+r_0^2}\log r+O_{r_0}(1).
\]
Hence the logarithmic error in \eqref{eq:1.4E} cannot in general be replaced by $o(H)$.
\end{remark}

\section{Exceptional values, low-count targets and sharpness}\label{sec:qualitative}

Theorem~\ref{thm:intro-counting} controls four targets even when all four are attained. We transfer their counts to a real puncture, then give a common geometric bound for the targets of small relative count in both settings. The same trigonometric example will give equality in the dimension bound on the plane and at the puncture.

\subsection{Counting at a real puncture}

\begin{corollary}[Full counting at a real puncture]\label{cor:puncture-counting}
Let $a\in\mathbb R$, and let $G$ be a real-symmetric holomorphic stem with values in $\mathbb C^4$ on $0<|z-a|<\rho$ with at least one component essential at $a$. Fix $r_0>\max\{1,\rho^{-1}\}$ and put
\[
 F(\zeta):=G(a+\zeta^{-1}),\qquad H_a(r):=T^E_{[1:F]}(r).
\]
Here $T^E$ is the exterior area characteristic from $r_0$. For $p\in\mathbb R^4\simeq\mathbb H$ use the complex-bilinear dot product to form $Q_p^G:=(G-p)\cdot(G-p)$. Its integrated zero count with full complex multiplicity is
\[
 \mathcal N_{a,p}(r):=
 \sum_{\substack{Q_p^G(z)=0\\1/r<|z-a|<1/r_0}}
 \operatorname{ord}_z(Q_p^G)\log(r|z-a|).
 \tag{5.1}\label{eq:6.5}
\]
With the absolute constant $c_*>0$ of Theorem~\ref{thm:intro-counting}, every real-affinely independent quadruple satisfies
\[
 \sum_{j=0}^3\mathcal N_{a,p_j}(r)
 \ge c_*H_a(r)-o_{\mathrm{exc}}(H_a(r)).
 \tag{5.2}\label{eq:6.6}
\]
The error divided by $H_a(r)$ tends to zero outside a set of finite linear measure in the reciprocal radius $r$. This set may depend on $G$, the targets and $r_0$.
\end{corollary}

\begin{proof}
Since $a$ is real, inversion preserves reflection and gives a real-symmetric exterior stem with an essential component at infinity. Since $Q_p^F(\zeta)=Q_p^G(a+\zeta^{-1})$, the change of variable $\zeta=(z-a)^{-1}$ preserves the zero orders and gives
\[
 r_0<|\zeta|<r\ \Longleftrightarrow\ 1/r<|z-a|<1/r_0,
 \qquad\log(r/|\zeta|)=\log(r|z-a|).
\]
Thus $\mathcal N_{a,p}(r)=N_{Q_p^F}(0,r)$ with the same exceptional radii as in Theorem~\ref{thm:intro-counting}.
\end{proof}

In particular, suppose three noncollinear targets are omitted near $a$. Taking $1/r_0$ inside their common omission neighborhood makes their three counts zero. For each fixed $p$ outside their affine plane, \eqref{eq:6.6} then reads
\[
 \mathcal N_{a,p}(r)\ge c_*H_a(r)-o_{\mathrm{exc}}(H_a(r)).
\]
The exceptional radii may still depend on $p$.

\subsection{Low-count targets and the big Picard theorem}

\begin{corollary}[Low-count targets]\label{cor:low-count}
Let $F$ be a real-symmetric holomorphic stem with values in $\mathbb C^4$, either nonconstant on the whole plane or defined on $E_R:=\{|z|>R\}$ with a component essential at infinity. For $p\in\mathbb R^4$ put
\[
 Q_p:=(F-p)\cdot(F-p),\qquad H:=T_{[1:F]},\qquad
 \theta_F(p):=\limsup_{r\to\infty}\frac{N_{Q_p}(0,r)}{H(r)} .
 \tag{5.3}\label{eq:7.1}
\]
Use the complex-bilinear dot product and the integrated zero count with full multiplicities. On $E_R$ take the area characteristic and count from a fixed inner radius $r_0>\max\{1,R\}$. The upper limit runs over all radii. At a real puncture $a$ with stem $G$ as in Corollary~\ref{cor:puncture-counting}, this gives
\[
 \theta_a(p):=\theta_F(p)=\limsup_{r\to\infty}
 \frac{\mathcal N_{a,p}(r)}{H_a(r)},\qquad F(\zeta)=G(a+\zeta^{-1}).
\]
With the absolute constant $c_*$ of Theorem~\ref{thm:intro-counting}, every real-affinely independent quadruple satisfies
\[
 \sum_{j=0}^3\theta_F(p_j)\ge c_* .
 \tag{5.4}\label{eq:7.2}
\]
Consequently there is a real affine two-plane $P$ such that
\[
 \{p\in\mathbb R^4:\theta_F(p)<c_*/4\}\subseteq P .
 \tag{5.5}\label{eq:7.3}
\]
The same plane contains $\{\theta_F\le\eta\}$ for every $0\le\eta<c_*/4$. At a real puncture it contains every value omitted in some punctured neighborhood of $a$.
\end{corollary}

\begin{proof}
The first main theorem and the quadratic height bound give $0\le\theta_F(p)\le2$. On the exterior disk the boundary error is negligible by \eqref{eq:6.4}. Changing the fixed inner radius changes both the count and the characteristic by $O(\log r)$, so it does not affect the upper limit.

Fix the quadruple and $\delta>0$. For all sufficiently large $r$, each ratio in \eqref{eq:7.1} is at most its upper limit plus $\delta$. Outside the exceptional set for this quadruple, Theorem~\ref{thm:intro-counting} gives
\[
 c_*-o(1)\le\sum_{j=0}^3\frac{N_{Q_{p_j}}(0,r)}{H(r)}
 \le\sum_{j=0}^3\theta_F(p_j)+4\delta .
\]
The good radii are unbounded. Letting $r\to\infty$ along them and then $\delta\downarrow0$ proves \eqref{eq:7.2}. If the set in \eqref{eq:7.3} had affine dimension at least three, it would contain four affinely independent points whose upper limits sum to less than $c_*$.

At a real puncture, if a value $p$ is omitted near $a$, we may increase $r_0$ for this $p$ until the count in \eqref{eq:6.5} vanishes by \eqref{eq:F}. For the original $r_0$ only finitely many zeros in a fixed compact annulus can contribute. Thus $\mathcal N_{a,p}(r)=O_p(\log r)$ and $\theta_a(p)=0$ by \eqref{eq:6.4}.
\end{proof}

The first three counts need not vanish for the fourth to have a positive lower bound. At a real puncture as in Corollary~\ref{cor:puncture-counting}, fix noncollinear $p_0,p_1,p_2$ and a point $p$ outside their affine plane. Moving the first three counts to the right in \eqref{eq:6.6} gives
\[
 \liminf_{\substack{r\to\infty\\r\notin\mathcal X_p}}
 \frac{\mathcal N_{a,p}(r)}{H_a(r)}
 \ge c_*-\sum_{j=0}^2\theta_a(p_j).
\]
Here $\mathcal X_p$ is the exceptional set of finite linear measure in the reciprocal radius for this quadruple. In particular, if the three upper limits are all less than $c_*/4$, the lower limit displayed above is strictly greater than $c_*/4$.

For an entire function omitting four real-affinely independent values, the four distances are zero-free by \eqref{eq:F}. A nonconstant stem would contradict \eqref{eq:7.2}. This recovers the necessity of affine dependence in the entire criterion of Ren and Zhao \cite{RZ2026}. At a real puncture we use the Laurent expansion at the center \cite{Stoppato2012}.

\begin{theorem}[Extension at a real point]\label{thm:real-extension}
Let $a\in\mathbb R$, and let $f$ be slice regular on the punctured ball $0<|q-a|<\rho$. Let $G=A+\mathrm i B$ be its holomorphic stem, so $f(x+Jy)=A(x,y)+JB(x,y)$. If $f$ omits four real-affinely independent targets on this ball, then every component of $G$ is meromorphic at $a$. Consequently, the singularity at this real point is removable or a pole.
\end{theorem}

\begin{proof}
If a component of $G$ were essential at $a$, Corollary~\ref{cor:low-count} would place all four omitted targets in one real affine two-plane. Hence each component is meromorphic at $a$.

At a real center the stem Laurent coefficients give the right quaternionic coefficients of $f$. An empty principal part gives a removable singularity. Otherwise the first nonzero Laurent term is $(q-a)^{-N}c_{-N}$ with $N>0$, so
\[
 (q-a)^N f(q)\longrightarrow c_{-N}\ne0\qquad(q\to a).
\]
Thus $|f(q)|\sim |c_{-N}|\,|q-a|^{-N}$, giving a pole.
\end{proof}

\begin{proof}[Proof of Theorem~\ref{thm:intro-big-picard}]
If all components of the stem were meromorphic at $a$, the Laurent argument above would give a removable singularity or a pole. Thus some component is essential. Corollary~\ref{cor:low-count} gives a real affine two-plane $P_a$ with
\[
 E_a(f)\subseteq\{p\in\mathbb H:\theta_a(p)<c_*/4\}\subseteq P_a .
\]
\end{proof}

\subsection{Sharpness and the role of the real center}

\begin{remark}[The trigonometric model]\label{rem:trig-model}
The trigonometric stem of Bisi and Winkelmann \cite{BW2020}, in orthonormal coordinates, is $F(z)=(\cos z,\sin z,0,0)$. Write $p=(a,b,c,d)$. If $a=b=0$, then $Q_p=1+c^2+d^2>0$ and $\theta_F(p)=0$. Otherwise put $R:=\sqrt{a^2+b^2}$ and choose $\phi$ with $a=R\cos\phi$, $b=R\sin\phi$. Then
\[
 Q_p(z)=K-2R\cos(z-\phi),\qquad K:=1+R^2+c^2+d^2.
\]
Since $K-2R=(R-1)^2+c^2+d^2$, we have $K\ge2R$. For $K>2R$, the zeros form the two simple sequences
\[
 z=\phi+2\pi k\pm i\operatorname{arcosh}(K/(2R)),
 \qquad k\in\mathbb Z.
\]
For $K=2R$, equivalently $R=1$ and $c=d=0$, the two sequences coincide and each zero has multiplicity two. Each sequence has $r/\pi+O_p(1)$ points in $|z|<r$, counted once. Integrating their sum gives the first asymptotic below. For the second, take circular means in
\[
 \log\|(1,F(z))\|=\tfrac12\log\bigl(1+\cosh(2\operatorname{Im}z)\bigr)
 =|\operatorname{Im}z|+O(1).
\]
Thus
\[
 N_{Q_p}(0,r)=\frac{2r}{\pi}+O_p(\log r),\qquad
 H(r)=\frac{2r}{\pi}+O(1),
\]
so $\theta_F(p)=1$. Since $c_*\le1$, the sets in Corollary~\ref{cor:low-count} for $\theta_F<c_*/4$ and $\theta_F\le\eta$ ($0\le\eta<c_*/4$) are all exactly the plane $\{a=b=0\}$.

The choice of characteristic matters here. Ammar's quaternionic characteristic \cite{Ammar2026} vanishes because $f$ has no poles and the stem of its slice symmetrization is $F\cdot F=1$, whereas $H$ grows linearly.
\end{remark}

Bisi and Winkelmann \cite{BW2020} observed that any prescribed real affine two-plane can be the omitted set of an entire slice regular function. We compute the relative counts for their construction and its inversion.

\begin{remark}[Sharpness of the dimension bound]
Let $P=c+V$ be a real affine two-plane, let $u,v$ be an orthonormal basis of $V^\perp$ and fix $R>0$. Consider the real-symmetric entire stem
\[
 F(z):=c+R(u\cos z+v\sin z).
\]
Writing $s:=(p-c)\cdot u$ and $t:=(p-c)\cdot v$, we obtain
\[
 Q_p(z)=R^2+|p-c|^2-2R(s\cos z+t\sin z).
\]
For $p\in P$ the distance is a positive constant. Otherwise the zeros, with their multiplicities, are those of the standard model in Remark~\ref{rem:trig-model} with target $(p-c)/R$ in coordinates starting with $u,v$. Translation and fixed nonzero scaling change the logarithm of the homogeneous norm by $O(1)$. Thus for $p\notin P$,
\[
 N_{Q_p}(0,r)=2r/\pi+O_p(\log r),\qquad H(r)=2r/\pi+O(1).
\]

At any real $a$ use the stem $G(z):=F((z-a)^{-1})$ and let $f$ be its slice regular function. The component along $u$ is essential at $a$. On the real axis $f(a+1/(k\pi))=c+(-1)^k Ru$ for positive integers $k$, excluding both a removable singularity and a pole. In the reciprocal variable we recover $F$. For each fixed target the count changes by $O(\log r)$ on removing the inner disk, and the characteristic changes by $O(\log r)$ by \eqref{eq:A.14}. Consequently
\[
 \theta_a(p)=\theta_F(p)=
 \begin{cases}
 0,&p\in P,\\
 1,&p\notin P .
 \end{cases}
\]
For $p\notin P$ the zeros $w_k$ of $Q_p$ with $|w_k|\to\infty$ give zeros $a+1/w_k$ of $Q_p^G$. By \eqref{eq:F} the corresponding quaternionic preimages $q_k$ satisfy $|q_k-a|=1/|w_k|$. Hence $E_a(f)=P$, and since $0<c_*\le1$, the low-count set in \eqref{eq:7.3} also equals $P$ in both settings.

For any fixed affinely independent quadruple take $P$ through the first three targets. The ratio of the sum of the four counts to the characteristic then tends to one in both settings. Thus even for that quadruple a coefficient valid for all such stems cannot exceed one.
\end{remark}

On a conjugate pair of nonreal components disjoint from the real axis, reflection connects two different branches. The preceding real-point argument does not apply to such a product domain. If a point on a singular sphere is essential, the density theorem of Ghiloni, Perotti and Stoppato \cite{GPS2020} concerns neighborhoods of the whole sphere.

\appendix
\section{Exterior characteristics, logarithmic derivatives, and Cartan estimates for fixed hyperplanes}
\label{app:exterior}

We derive the two forms of Cartan's estimate needed here, keeping the inner boundary term of Jensen's formula. The distinction between the plane and the exterior disk already occurs for the distance $Q_0(\zeta)=\zeta^2$ in the identity example. It is a unit on the exterior disk, but its winding number is two.

Quang's second main theorems for curves in semiabelian varieties illustrate two distinctions. The annular characteristic in \cite{Quang2022} uses both moving boundary circles, whereas we fix the inner circle. The punctured-disk estimate in \cite{Quang2012} gives a finite truncation level depending on the curve and the divisor. The inequality $N^{[1]}\le N/2$ for the pullback of the branch divisor in the entire omission proof \cite{RZ2026} uses truncation at one. Noguchi's exterior theorem \cite{Noguchi2024} concerns a map to a Lie algebra together with its exponential. A nonzero winding number prevents taking a single-valued logarithm directly.

\subsection{The exterior characteristic and Jensen's formula with winding number}

Write \(E_R=\{\zeta\in\mathbb C:|\zeta|>R\}\). A meromorphic germ at the exterior end is defined on some \(E_R\) and may have an essential singularity at \(\infty\). For each finite construction, choose a common exterior domain and then fix \(r_0>R\) so that the nonzero functions involved have no zeros or poles on the inner circle. For \(r>r_0\) the exterior counts, proximity and scalar characteristic are
\[
\begin{aligned}
N_f(0,r)&:=\sum_{r_0<|a|<r}\max\{\operatorname{ord}_a f,0\}\log\frac r{|a|},\\
N_f(\infty,r)&:=N_{1/f}(0,r),\\
m(r,f)&:=\frac1{2\pi}\int_0^{2\pi}\log^+|f(re^{i\theta})|\,d\theta,
\qquad T(r,f):=m(r,f)+N_f(\infty,r).
\end{aligned}
\tag{A.1}\label{eq:A.1}
\]
A bar on a count denotes truncation at one. If a prescribed inner circle meets a divisor, first enlarge the radius and then return to the original circle in the estimates. Moving the fixed inner circle changes the integrated contribution of finitely many zeros and poles by \(O_f(\log r)\). We use only nonzero functions in reciprocals and logarithmic derivatives.

Set
\[
\kappa_f:=\frac1{2\pi i}\int_{|\zeta|=r_0}\frac{f'}f\,d\zeta,\qquad
A_f(r):=\frac1{2\pi}\int_0^{2\pi}\log|f(re^{i\theta})|\,d\theta.
\tag{A.2}\label{eq:A.2}
\]
Then
\[
A_f(r)=A_f(r_0)+\kappa_f\log(r/r_0)+N_f(0,r)-N_f(\infty,r).
\tag{A.3}\label{eq:A.3}
\]
Indeed, \(rA'_f(r)\) is the winding number on a circle avoiding the divisor. The argument principle and integration against \(dr/r\) give \eqref{eq:A.3}, with continuity at circles through divisor points.

Since \(m(r,f)-m(r,1/f)=A_f(r)\), we obtain
\[
\begin{aligned}
T(r,f)-T(r,1/f)&=\kappa_f\log(r/r_0)+A_f(r_0),\\
T(r,f^k)&=|k|T(r,f)+O_{f,k}(\log r),\qquad k\in\mathbb Z\setminus\{0\},\\
N_f(0,r)&\leq T(r,f)+O_f(\log r).
\end{aligned}
\tag{A.4}\label{eq:A.4}
\]
For positive integer powers, the equality has no error term. The proximity functions and local pole orders give
\(T(r,fg)\leq T(r,f)+T(r,g)\) and
\(T(r,f+g)\leq T(r,f)+T(r,g)+\log2\).
The corresponding quotient estimate follows from \eqref{eq:A.4}.

In particular, for a holomorphic unit \(U\),
\[
 A_U(r)=A_U(r_0)+\kappa_U\log(r/r_0).
 \tag{A.5}\label{eq:A.5}
\]

\subsection{Reduction to a whole-plane meromorphic function}

\begin{lemma}
Every nonzero meromorphic germ \(f\) at the exterior end has, on some \(E_{r_0}\), an exact representation
\[
f(\zeta)=F_0(\zeta)\exp b(1/\zeta),
\tag{A.6}\label{eq:A.6}
\]
where \(F_0\) is meromorphic on \(\mathbb C\), and \(b\) is holomorphic near zero with \(b(0)=0\). The exterior divisors of \(f\) and \(F_0\) agree.
\end{lemma}

\begin{proof}
Increase the inner radius so that the retained exterior divisor has no finite accumulation point in \(\mathbb C\). This is possible because a neighborhood of the new inner circle remains in the original domain. Realize the zero and pole divisors by Weierstrass products, and let \(G\) be their quotient. Then \(f/G\) is a holomorphic unit on the chosen exterior domain.

Let \(m\) be the winding number of \(f/G\). Multiplication by \(\zeta^{-m}\) makes this winding number zero, so the resulting unit has a single-valued holomorphic logarithm \(a\). Split its Laurent series into its nonnegative and negative powers.
\[
 (f/G)\zeta^{-m}=e^{a(\zeta)},\qquad
 a(\zeta)=a_+(\zeta)+b(1/\zeta).
\]
Here \(a_+\) is entire and \(b\) is holomorphic near zero with \(b(0)=0\). Thus \(F_0:=G\zeta^m e^{a_+}\) is meromorphic on the plane and gives \eqref{eq:A.6}.
\end{proof}

On a sufficiently large exterior domain, the multiplier and its reciprocal are bounded, so the proximity functions differ by \(O_f(1)\). The additional terms in the whole-plane characteristic arise only from finitely many poles in the fixed inner disk and the contribution at the origin. Consequently,
\[
T(r,f)=T_{\mathbb C}(r,F_0)+O_f(\log r),\qquad
\frac{f'}f=\frac{F_0'}{F_0}+O_f(r^{-2}).
\tag{A.7}\label{eq:A.7}
\]
The characteristic on \(\mathbb C\) includes the origin. The multiplier in \eqref{eq:A.6} depends on \(f\), so we use the reduction for scalar estimates and keep the original functions in the Gram and Wronskian identities.

\subsection{Logarithmic derivatives and derivatives of fixed order}

For a nonconstant meromorphic function \(f\) on \(\mathbb C\), the classical logarithmic derivative lemma gives
\[
m\left(r,\frac{f'}f\right)
\leq_{\rm exc}\log T_{\mathbb C}(r,f)
              +2\log^+\log T_{\mathbb C}(r,f)+O_f(1).
\tag{A.8}\label{eq:A.8}
\]
This is the logarithmic derivative estimate recorded by Ru \cite{Ru2001} and by Guo, Sun and Wang \cite{GSW2021}, with the precision parameter set equal to one. Throughout, \({\rm exc}\) means that a set of radii of finite linear Lebesgue measure is omitted. In particular,
\[
m\left(r,\frac{f'}f\right)
\leq_{\rm exc}C\bigl(\log^+T_{\mathbb C}(r,f)+\log r+1\bigr)+O_f(1),
\tag{A.9}\label{eq:A.9}
\]
with an absolute \(C\). Nonzero constant functions satisfy the estimate directly.

An exterior logarithmic derivative estimate was given by Noguchi \cite{Noguchi1981}. Here the reduction \eqref{eq:A.6} makes the dependence of the error explicit. Apply \eqref{eq:A.9} to \(F_0\). By \eqref{eq:A.7},
\[
m\left(r,\frac{f'}f\right)
=O_f\bigl(\log^+T(r,f)+\log r+1\bigr)
\tag{A.10}\label{eq:A.10}
\]
outside an exceptional set of finite linear measure. If \(F_0\) is constant, use \eqref{eq:A.7} directly. More explicitly,
\(T_{\mathbb C}(r,F_0)\leq T(r,f)+C_f\log r+C_f\).
Taking logarithms adds at most \(O_f(\log\log r+1)\), already covered by \eqref{eq:A.10}.

Combining \eqref{eq:A.10} with local pole orders gives, outside the same exceptional set,
\[
\begin{aligned}
T(r,f')&\leq3T(r,f)+O_f\bigl(\log^+T(r,f)+\log r+1\bigr),\\
T\left(r,\frac{f'}f\right)
&\leq\overline N_f(0,r)+\overline N_f(\infty,r)
       +O_f\bigl(\log^+T(r,f)+\log r+1\bigr).
\end{aligned}
\tag{A.11}\label{eq:A.11}
\]
For the first inequality, use \(m(f')\leq m(f)+m(f'/f)\) and the fact that differentiation changes a pole of order \(m\) into one of order \(m+1\leq2m\). For the second, the logarithmic derivative has only simple poles, supported on the original zeros and poles.

For a fixed \(k\ge1\), when all intermediate derivatives are nonzero, write
\[
 \frac{f^{(k)}}{f}=\prod_{j=0}^{k-1}\frac{f^{(j+1)}}{f^{(j)}}.
\]
Iteration of \eqref{eq:A.9} and the local pole bound on the plane, or of \eqref{eq:A.10}--\eqref{eq:A.11} on the exterior domain, gives
\[
 m(r,f^{(k)}/f)\le_{\rm exc}\mathscr R_\Omega(\log^+ T(r,f)+\log r+1).
 \tag{A.12}\label{eq:A.12}
\]
Here \(\mathscr R_\Omega\) has the meaning given in Section~\ref{sec:counting}. On the plane its multiplicative constant depends only on \(k\), since each derivative increases a pole order by one and \eqref{eq:A.9} has an absolute coefficient. Only finitely many exceptional sets enter the product. If an intermediate derivative vanishes identically, the higher derivatives vanish as well.

\subsection{Reduced projective lifts, inner boundary flux, and the first main identity}

Let \(\Phi:E_R\to\mathbb P^n\) be holomorphic. Choose a homogeneous coordinate that is not identically zero on the curve. Coordinate ratios give a meromorphic representation \(f=(f_0,f_1,\ldots,f_n)\), with \(f_0=1\). Put
\[
\mu(a):=\min_{0\le i\le n}\operatorname{ord}_a f_i.
\tag{A.13}\label{eq:A.13}
\]
Omit identically zero coordinates in this minimum. As in the proof of \eqref{eq:A.6}, restrict to a slightly smaller end still containing the inner circle before realizing the divisor by a meromorphic function $h$ with $\operatorname{ord}_a h=\mu(a)$. Then $g_i=f_i/h$ are holomorphic without common zeros, so $g$ is a reduced lift. Two reduced lifts differ by a holomorphic unit, since their ratios on nonvanishing coordinates agree.

Let \(A_g\) be the circular mean of the logarithm of the Euclidean norm of the lift, and \(\gamma_g\) its inner boundary flux. Then the area characteristic satisfies
\[
A_g(r):=\operatorname{mean}_{|\zeta|=r}\log\|g\|,\quad
\gamma_g:=r_0A_g'(r_0),\quad
T_\Phi(r)=A_g(r)-A_g(r_0)-\gamma_g\log(r/r_0).
\tag{A.14}\label{eq:A.14}
\]
The function \(\log\|g\|\) is smooth and subharmonic. Green's formula gives
\[
T_\Phi(r)=\int_{r_0}^{r}\frac{dt}{t}
 \int_{r_0<|\zeta|<t}\frac{\Delta\log\|g(\zeta)\|}{2\pi}\,dA(\zeta).
\tag{A.15}\label{eq:A.15}
\]
Here \(\Delta\) is the real two-dimensional Laplacian, which fixes the Fubini--Study normalization in this formula. In particular, \(T_\Phi\) is nonnegative and increasing. Replacing \(g\) by \(bg\) for a holomorphic unit \(b\) adds a constant and \(\kappa_b\log(r/r_0)\) to \(A_g\), by \eqref{eq:A.5}, and adds \(\kappa_b\) to \(\gamma_g\). These changes cancel in \eqref{eq:A.14}. Changing the inner radius adds only the radial integral of the area in a fixed compact annulus, at a cost of \(O_\Phi(\log r)\).

For \([1:f]=[g_0:g_1]\), reducedness says that the zero order of \(g_0\) is exactly the pole order of \(f\). From
\[
\log\|g\|=\log|g_0|+\tfrac12\log(1+|f|^2),\qquad
0\leq\tfrac12\log(1+|f|^2)-\log^+|f|\leq\tfrac12\log2
\]
and \eqref{eq:A.3}, we obtain
\[
T_{[1:f]}(r)=T(r,f)+O_f(\log r).
\tag{A.16}\label{eq:A.16}
\]

For a nonzero fixed linear form \(L\) that does not vanish identically on the curve, let \(\|L\|\) be the Euclidean norm of its coefficient vector. Define its Weil function and intersection count by
\[
\lambda_L(\Phi):=\log\|g\|+\log\|L\|-\log|L(g)|,\qquad
N_\Phi(L;r):=N_{L(g)}(0,r).
\tag{A.17}\label{eq:A.17}
\]
Cauchy--Schwarz gives \(\lambda_L\geq0\). Jensen's formula gives the exact identity
\[
\operatorname{mean}\lambda_L+N_\Phi(L;r)
=T_\Phi(r)+(\gamma_g-\kappa_{L(g)})\log(r/r_0)+C_{g,L,r_0}.
\tag{A.18}\label{eq:A.18}
\]
The coefficient in parentheses is a fixed inner boundary flux and in general cannot be included in \(O(1)\).

The pole count of \(u=L_i(g)/L_0(g)\) is at most \(N_{L_0(g)}(0,r)\), and
\(\log^+|u|\leq\lambda_{L_0}(\Phi)+C_{L_i,L_0}\). Hence
\[
T\left(r,\frac{L_i(g)}{L_0(g)}\right)
\leq T_\Phi(r)+O_{\Phi,L_i,L_0}(\log r)
\tag{A.19}\label{eq:A.19}
\]
whenever the denominator is not identically zero. Constant and zero ratios are included. In the reverse direction,
\[
T_{[1:f_1:\cdots:f_n]}(r)
\leq\sum_{i=1}^{n}T(r,f_i)+O_f(\log r).
\tag{A.20}\label{eq:A.20}
\]
Indeed, for the tuple \((1,f_1,\ldots,f_n)\), the quantity \(-\mu\) in \eqref{eq:A.13} is the maximum of the pole orders, hence is at most their sum. Combining
\[
\tfrac12\log(1+\textstyle\sum_i|f_i|^2)
\leq\sum_i\log^+|f_i|+\tfrac12\log(n+1)
\]
with \eqref{eq:A.3} proves \eqref{eq:A.20}.

Let \(h\) be a reduced lift of another projective curve \(\Psi\). The Segre product of \(\Phi\) and \(\Psi\) has reduced lift \(g\otimes h=(g_i h_j)_{i,j}\). For a common inner radius, \(\|g\otimes h\|=\|g\|\|h\|\), and the fluxes also add. Thus
\[
T_{\operatorname{Segre}(\Phi,\Psi)}=T_\Phi+T_\Psi.
\tag{A.21}\label{eq:A.21}
\]
We will also use Jensen's formula before reducing the coordinates. For a meromorphic tuple $y\not\equiv0$ let $\nu_z(y)$ be the minimum order of its coordinates, omitting identically zero entries. If $g$ is a reduced lift of $[y]$, then $y=hg$ for a meromorphic scalar $h$. Since at least one $g_i$ is nonzero at each point,
\[
 \operatorname{ord}_zh=\nu_z(y),\qquad
 N(\nu(y);r)=N_h(0,r)-N_h(\infty,r),
\]
where the signed sum uses the weights specified after \eqref{eq:1.1}. Equations \eqref{eq:A.3} and \eqref{eq:A.14} give
\[
 \left\langle\log\|y\|\right\rangle
 =T_{[y]}+N(\nu(y);r)+\mathscr E(r),
 \qquad |\mathscr E(r)|\le\mathscr B_\Omega(r).
 \tag{A.21a}\label{eq:signed-lift}
\]
Here the brackets mean circular average. The exterior error is $(\gamma_g+\kappa_h)\log(r/r_0)$ plus a constant. On the plane the ordinary Jensen formula gives the same identity with bounded error, including the order at the origin. We always compute the flux with the Euclidean norm. An equivalent norm in a circular mean changes that mean by $O(1)$.

\subsection{Cartan estimates for fixed hyperplanes}

On the plane the same divisor construction gives a reduced entire lift $g$, and $T_\Phi=A_g(r)-\log\|g(0)\|$. Jensen's formula gives the plane versions of \eqref{eq:A.16}--\eqref{eq:A.20} with bounded errors.

On the plane, \eqref{eq:A.28} is Cartan's second main theorem for hyperplanes in general position \cite{Cartan1933}. For arbitrary fixed hyperplanes, Vojta \cite{Vojta1997} takes the pointwise maximum over independent subfamilies. Ru \cite{Ru1997} sharpens the error term. We give the Wronskian argument in both domains to keep track of the inner boundary term in \eqref{eq:A.22}.

\begin{theorem}
Let \(\Phi:\Omega\to\mathbb P^n\) be a holomorphic curve, linearly nondegenerate over \(\mathbb C\), with \(n\ge1\) and \(\Omega=\mathbb C\) or \(E_R\). Let \(L_1,\ldots,L_q\) be nonzero fixed linear forms. Suppose some \(n+1\) are independent and let \(J\) range over all such subsets. Fix a holomorphic lift \(g\) with no common zero. Use the circular mean \(\langle\cdot\rangle\) on \(|z|=r\) and the Weil functions and full intersection counts in \eqref{eq:A.17}. On \(E_R=\{|z|>R\}\) take all characteristics and counts from the same fixed inner radius \(r_0>R\). Write \(W:=\det(g_i^{(k)})_{0\le k,i\le n}\), and write \(N_W\) for its full zero count. Put \(S_\Phi:=\log^+T_\Phi+\log r+1\). Then
\[
 \left\langle\max_J\sum_{j\in J}\lambda_{L_j}(\Phi)\right\rangle
 \le_{\rm exc}(n+1)T_\Phi-N_W+\mathscr R_\Omega(S_\Phi).
 \tag{A.22}\label{eq:A.22}
\]
If the hyperplanes are in general position, then
\[
 (q-n-1)T_\Phi\le_{\rm exc}
 \sum_{j=1}^qN_\Phi(L_j;r)-N_W+\mathscr R_\Omega(S_\Phi).
 \tag{A.23}\label{eq:A.28}
\]
Both estimates hold for all sufficiently large radii outside a set of finite linear measure. On the plane the error is \(C_{n,q}S_\Phi+O(1)\). On the exterior disk it is \(O(S_\Phi)\), with a constant that may depend on the curve, the forms and \(r_0\).
\end{theorem}

\begin{proof}
Linear nondegeneracy gives \(W\not\equiv0\). Indeed, divide the coordinates by a nonzero one and expand the resulting Wronskian along the column of \(1\). If the determinant vanished, induction would give a constant linear dependence among the derivatives of the ratios. Integration would yield a dependence among the original coordinates.

For \(J=\{j_0,\ldots,j_n\}\), put
\[
 f_i:=L_{j_i}(g),\qquad h_i:=f_i/f_0,\qquad
 D_J:=\frac{W(f_0,\ldots,f_n)}{f_0\cdots f_n}.
\]
The constant change of basis in the Wronskian gives
\[
 \sum_{j\in J}\lambda_{L_j}(\Phi)
 =(n+1)\log\|g\|-\log|W|+\log|D_J|+C_J .
 \tag{A.24}\label{eq:A.24}
\]
The identity \(W(bu_0,\ldots,bu_n)=b^{n+1}W(u_0,\ldots,u_n)\) follows by triangular row operations in the Leibniz rule. With \(b=f_0\) it gives
\[
 D_J=\det\bigl(h_i^{(k)}/h_i\bigr)_{1\le k,i\le n}.
 \tag{A.25}\label{eq:A.25}
\]
Thus \eqref{eq:A.12} applies to ratios whose characteristics are at most \(T_\Phi+\mathscr B_\Omega(r)\), independently of the choice of lift, by \eqref{eq:A.19} and its plane version. There are at most \(\binom{q}{n+1}\) determinants of fixed size. Bounding the maximum of their positive logarithms by the sum gives
\[
 \langle\max_J\log^+|D_J|\rangle\le_{\rm exc}\mathscr R_\Omega(S_\Phi).
\]
The plane multiplicative constant depends only on \(n,q\).

On the plane, Jensen's formula gives
\((n+1)A_g-A_W=(n+1)T_\Phi-N_W+O(1)\).
On the exterior domain, \eqref{eq:A.3} and \eqref{eq:A.14} instead give
\[
 (n+1)A_g-A_W=(n+1)T_\Phi-N_W+
 \bigl((n+1)\gamma_g-\kappa_W\bigr)\log(r/r_0)+C.
 \tag{A.26}\label{eq:A.27}
\]
For an exterior holomorphic unit \(b\), the Wronskian identity above gives
\[
 \gamma_{bg}=\gamma_g+\kappa_b,\qquad
 \kappa_{W(bg)}=\kappa_W+(n+1)\kappa_b .
\]
Thus the logarithmic coefficient in \eqref{eq:A.27} is independent of the lift. Take the maximum over \(J\) in \eqref{eq:A.24} and then the circular mean to obtain \eqref{eq:A.22}.

In general position select the \(n+1\) largest Weil functions at each point. Any \(n+1\) normalized independent forms have a positive lower bound for their maximum modulus on unit vectors. There are finitely many subsets, so every remaining Weil function is bounded above by a constant depending on the forms. Thus the mean of the sum of all $q$ Weil functions exceeds the left side of \eqref{eq:A.22} by at most a constant. The first main identity \eqref{eq:A.18} and its plane version now give \eqref{eq:A.28}. For the coordinate hyperplanes and the sum hyperplane \(q=n+2\), so the characteristic on the left has coefficient one.
\end{proof}

\subsection{Logarithmic errors and exceptional radii}

For $r>1$ and $X,Y\ge0$, suppose $T\le C_{\rm dep}(1+Y+X+\log r)$. Then
\[
 \mathscr R_\Omega(\log^+ T+\log r+1)
 \le \mathscr R_\Omega\bigl(\log(1+Y)+\log r+1\bigr)+X .
 \tag{A.27}\label{eq:A.38}
\]
Indeed, $\log^+T\le\log(1+Y)+\log(1+X)+\log r+O_{\rm dep}(1)$.
For any fixed multiplier $D>0$, the inequality
$D\log(1+X)\le X+O_D(1)$ keeps the coefficient of $X$ independent of the curve, even on the exterior disk. As in Section~\ref{sec:coefficient-heights}, the constants in $\mathscr R_\Omega$ may increase.

We compare heights only where all preceding estimates hold. The finite union of exceptional sets still has finite linear measure.

\section{Common zeros with absolute coefficient heights retained}
\label{app:gcd}

To continue the descent in Section~\ref{sec:descent}, we need either a bound for common zeros or a fixed monomial of controlled height.

We adapt the finite coefficient expansion of Levin and Wang \cite{LW2020}. Guo, Sun and Wang \cite{GSWRoots2021} use differentiation and common-zero estimates for power identities. Guo and Wang \cite{GW2024} retain coefficient heights on the plane. Ru and Wang \cite{RW2026} give a monomial alternative for coordinates meromorphic on $\mathbb C$ and invertible on the punctured surface where they measure height. Here we work on $\mathbb C$ and $E_R$ and keep both the absolute coefficient heights and the full coordinate divisors on the given domain.

For constant coefficients, Corvaja, Levin and Zannier \cite{CLZ2022} bound the common-zero degree of two coprime polynomials on a one-dimensional torus coset $x_i=a_it^{m_i}$ unless the subgroup lies in a codimension-one subtorus of bounded degree. In that case a nontrivial monomial with bounded exponents is constant on the coset.

\subsection{Statement}

\begin{theorem}[Common zeros and monomial relations]\label{thm:height-gcd}
Let \(\Omega=\mathbb C\) or \(E_R=\{|z|>R\}\), and let \(U=(U_1,\ldots,U_\rho)\), \(\rho\ge1\), have meromorphic coordinates, none identically zero, on \(\Omega\). Let \(A,B\) be coprime nonconstant polynomials of degree at most \(d\) in \(X_1,\ldots,X_\rho\) over the meromorphic function field \(\mathcal M(\Omega)\).
On \(E_R\) fix a common inner radius \(r_0>\max\{1,R\}\). Suppress \(r\) in \(T_h:=T(r,h)\) and the counts. For \(P=\sum_v p_vX^v\), write
\[
 M_U:=\max_\alpha T_{U_\alpha},\qquad
 \mathcal E_U:=\sum_{\alpha=1}^\rho\bigl(N_{U_\alpha}(0)+N_{U_\alpha}(\infty)\bigr),
 \qquad \mathfrak h(P):=\sum_{p_v\not\equiv0}T_{p_v}.
\]
Use full multiplicities throughout and set $S_U:=\log(1+M_U)+\log r+1$.

For every \(\varepsilon>0\) there are constants \(C,L>0\) depending only on \(\rho,d,\varepsilon\) with the following property. If neither \(A(U)\) nor \(B(U)\) vanishes identically, then either their common-zero count, taken with the smaller zero order at each common zero, satisfies
\[
 N_{\gcd}(A(U),B(U);r)
 \le_{\mathrm{exc}}\varepsilon M_U+
 C\bigl(\mathfrak h(A)+\mathfrak h(B)+\mathcal E_U\bigr)+\mathscr R_\Omega(S_U),
 \tag{B.1}\label{eq:B.3}
\]
or there is a fixed \(0\ne v\in\mathbb Z^\rho\), \(|v|_1\le L\), for which \(U^v:=\prod_\alpha U_\alpha^{v_\alpha}\) satisfies
\[
 T_{U^v}\le_{\mathrm{exc}}
 C\bigl(\mathfrak h(A)+\mathfrak h(B)+\mathcal E_U\bigr)+\mathscr R_\Omega(S_U).
 \tag{B.2}\label{eq:B.4}
\]
If either evaluation vanishes identically, the monomial estimate \eqref{eq:B.4} holds. Each bound holds for all sufficiently large radii outside a set of finite linear measure. The error $\mathscr R_\Omega(S_U)$ of Section~\ref{sec:counting} is $C_{\rho,d,\varepsilon}S_U+O(1)$ on the plane and $O(S_U)$ on the exterior disk. The additive constant on the plane, the exterior error constant, the starting radius and the exceptional set may depend on the functions and, on $E_R$, the fixed inner radius.
\end{theorem}

We deduce \eqref{eq:B.4} from a minimal linear dependence over $\mathbb C$ among terms with distinct exponents. In one variable a resultant gives \eqref{eq:B.3}. In several variables we expand the coefficients to pass to fixed hyperplanes. If the resulting curve is linearly degenerate, we obtain \eqref{eq:B.4} again. Otherwise Cartan's theorem gives an upper bound for the circular mean of a pointwise maximum of sums of Weil functions. For a lower bound on the same mean we count common zeros before projective reduction and choose a monomial basis of a quotient space at each point. The basis contains only a fraction $O(m^{-2})$ of the monomials of degree $m$. Each basis monomial contributes a factor $m$ in the proximity estimate, so after division by the number of complementary monomials the resulting coefficient is $O(m^{-1})$. With $m$ fixed, we choose the expansion length so that the characteristic terms in the two bounds nearly cancel.

Write $\beta_\Omega(r):=1$ on the plane and $\beta_\Omega(r):=1+\log r$ on $E_R$. Constants in $O(\beta_\Omega)$ may depend on the functions. We use \eqref{eq:A.22} and \eqref{eq:A.28} with the nonnegative $N_W$ discarded.

\subsection{A monomial from a minimal dependence}

Let $c_1,\ldots,c_s$ be nonzero meromorphic functions. Let $n_i\in\mathbb Z^\rho$ be pairwise distinct, with $|n_i|_1\le b$, and suppose that the terms
\[
 t_i:=c_iU^{n_i},\qquad 1\le i\le s,
\]
are linearly dependent over \(\mathbb C\). Then there is \(v=n_i-n_j\ne0\), with \(|v|_1\leq2b\), such that
\[
 T_{U^v}\le_{\mathrm{exc}}
 C_{s,b,\rho}\left(\sum_{i=1}^sT_{c_i}+\mathcal E_U\right)+\mathscr R_\Omega(S_U).
 \tag{B.3}\label{eq:B.7}
\]

Choose a minimal linearly dependent subfamily over \(\mathbb C\). After reindexing, it has a relation
\(\sum_{i=1}^k\lambda_it_i=0\), with every \(\lambda_i\in\mathbb C^*\), and each proper subfamily independent. For $k=2$ a term ratio is constant and \eqref{eq:B.7} follows from the height of the coefficient ratio. For $k\ge3$ put
\[
 f_i:=\lambda_it_i,\qquad f_k=-\sum_{i<k}f_i,\qquad
 \Phi:=[f_1:\cdots:f_{k-1}]\in\mathbb P^{k-2}.
\]
The first $k-1$ functions are independent. Apply the estimate for a sum of monomials in \eqref{eq:sum-bound} to these functions. Their sum is $-f_k$, so in this case its zero count is bounded by $N_{c_k}(0)+b\mathcal E_U$. We obtain
\[
 T_\Phi\le_{\rm exc}
 C_{k,b,\rho}\left(\sum_{i=1}^k T_{c_i}+\mathcal E_U\right)
 +\mathscr R_\Omega(S_U).
 \tag{B.4}\label{eq:B.8}
\]
Since $k\ge3$, two coordinates give
\[
 U^{n_1-n_2}=\frac{f_1}{f_2}\,\frac{\lambda_2c_2}{\lambda_1c_1}.
\]
The characteristic of the first factor is at most \(T_\Phi+O(\beta_\Omega)\) by \eqref{eq:A.19}. The coefficient heights bound the second, and \(n_1\ne n_2\), proving \eqref{eq:B.7}.

In particular, a formally nonzero Laurent relation \(P(U)=0\) gives \eqref{eq:B.7} after like exponents have been collected, with \(c_i\) equal to its nonzero coefficients.

\subsection{Homogenization, ideal dimensions, and the finite coefficient list}

We first treat \(\rho\geq2\). If \(A(U)\) or \(B(U)\) is identically zero, the preceding argument already gives \eqref{eq:B.4}. Assume both evaluations are nonzero. Write \(d_A:=\deg A\), \(d_B:=\deg B\). To give the two forms the same degree $d_0:=d_A d_B\le d^2$, take the homogeneous polynomials in $X_0,X_1,\ldots,X_\rho$ of degree $d_0$ determined by
\[
 \mathcal F(1,X)=A(X)^{d_B},\qquad \mathcal G(1,X)=B(X)^{d_A}.
\]
These forms are coprime. Exact homogenization introduces no factor \(X_0\), and any other common factor would dehomogenize to a common factor of the original polynomials. Positive integer powers do not decrease a common positive vanishing order. It therefore suffices to estimate \(\mathcal F(g),\mathcal G(g)\), where
\[
 g:=(1,U_1,\ldots,U_\rho),\quad
 T_g:=T_{[1:U_1:\cdots:U_\rho]},\quad
 M_U\le T_g+O(\beta_\Omega),\qquad T_g\le\rho M_U+O(\beta_\Omega).
 \tag{B.5}\label{eq:B.9}
\]
Write
\[
 \mathcal H:=\mathfrak h(\mathcal F)+\mathfrak h(\mathcal G)
 \le C_{\rho,d}\bigl(\mathfrak h(A)+\mathfrak h(B)\bigr)+O(\beta_\Omega).
 \tag{B.6}\label{eq:B.10}
\]

Let \(\mathscr P_m\) be the vector space over \(\mathcal M(\Omega)\) of homogeneous forms of degree \(m\) in \(X_0,\ldots,X_\rho\). Fix \(m\geq2d_0\), and let \(I_m:=(\mathcal F,\mathcal G)_m\) be the degree-\(m\) part of the ideal generated by \(\mathcal F,\mathcal G\). All dimensions in this subsection are over \(\mathcal M(\Omega)\). Coprimality gives the exact sequence
\[
 0\longrightarrow\mathscr P_{m-2d_0}
 \xrightarrow{H\mapsto(-\mathcal GH,\mathcal FH)}
 \mathscr P_{m-d_0}\oplus\mathscr P_{m-d_0}
 \xrightarrow{(R,S)\mapsto R\mathcal F+S\mathcal G}
 I_m\longrightarrow0
\]
Indeed, a relation \(R\mathcal F=-S\mathcal G\) forces \(\mathcal G\mid R\) and \(\mathcal F\mid S\). Consequently,
\[
 \begin{split}
 \ell&:=\dim I_m=
 2\binom{m-d_0+\rho}{\rho}-\binom{m-2d_0+\rho}{\rho},\\
 \ell_0&:=\dim(\mathscr P_m/I_m)=\binom{m+\rho}{\rho}-\ell.
 \end{split}
 \tag{B.7}\label{eq:B.11}
\]
Here \(\ell\asymp m^\rho\). The formula for \(\ell_0\) is a second difference, with step \(d_0\), of the degree-\(\rho\) polynomial \(\binom{m+\rho}{\rho}\). Thus \(\ell_0=O(m^{\rho-2})\) uniformly for bounded \(d_0\). The contribution of the quotient basis to the coefficient of \(T_g\) in \eqref{eq:B.25} is therefore small for large \(m\), since \(m\ell_0/\ell\to0\).

For a multi-index $a$ write $|a|:=\sum_{i=0}^{\rho}a_i$. We use two bases. Fix a basis $\phi_1,\ldots,\phi_\ell$ of the ideal piece $I_m$ from the generators
\[
 \{\mathcal F X^a,\mathcal G X^a:|a|=m-d_0\}.
\]
A basis of the quotient will let us write every other monomial modulo $I_m$ in terms of the chosen ones. At each $z$ where the $U_\alpha$ are finite, we will choose the basis so that $|g(z)^\beta|\le |g(z)^a|$ for every basis monomial $X^\beta$ used to represent $X^a$. Cartan's theorem takes a maximum over a fixed finite family, so we prepare the forms for all possible bases.

Let $I$ index a monomial basis of $\mathscr P_m/I_m$. For each complementary monomial $X^a$ the two bases determine a relation
\[
 R_{I,a}:=X^a+\sum_{\beta\in I}c_{a\beta}X^\beta
          =\sum_{i=1}^\ell d_{ai}\phi_i .
\]
For each $I$ the $\ell$ relations $R_{I,a}$ are independent over $\mathcal M(\Omega)$, since their coefficient matrix on the complementary monomials is the identity. Thus the rows $(d_{ai})_i$ are independent over this field. Our aim is to express the evaluations $R_{I,a}(g)$ by fixed linear forms after enlarging the list of coordinates $\phi_i(g)$.

The joint basis consisting of the \(\phi_i\) and the \(X^\beta\), \(\beta\in I\), has a coefficient matrix with entries among the coefficients of \(\mathcal F,\mathcal G\) and fixed constants. Cramer's rule expresses the \(c_{a\beta}\) and \(d_{ai}\) as ratios of minors, with a denominator nonzero in \(\mathcal M(\Omega)\). Over all \(I,a\), let \(\mathscr C\) contain the nonzero $c_{a\beta}$ and $d_{ai}$. The sizes and number of these matrices are bounded in terms of $\rho,m,d_0$. The height bound for rational operations, including reciprocals by Jensen's formula, gives
\[
 \sum_{\alpha\in\mathscr C}T_\alpha
 \le C_{\rho,m,d_0}\mathcal H+O(\beta_\Omega).
 \tag{B.8}\label{eq:B.12}
\]

\subsection{A uniform bound for the length of coefficient expansion}

The rows $(d_{ai})_i$ have meromorphic entries. We expand these entries over $\mathbb C$ so that we can use \eqref{eq:A.22} without appreciably increasing the coefficient of the characteristic.

Let \(\alpha_1,\ldots,\alpha_k\) be the distinct nonzero entries $d_{ai}$ from all quotient bases. The number \(k\) is bounded in terms of \(\rho,m,d_0\), and \eqref{eq:B.12} controls the sum of their heights. Let \(V(s)\) be the complex vector space spanned by monomials of degree at most \(s\) in these coefficients, and write \(u(s):=\dim_\mathbb C V(s)\). Then
\[
 u(0)=1,\qquad u(s)\le\binom{s+k}{k}.
\]
Multiplication by any entry $\alpha_i$ takes $V(s)$ into $V(s+1)$,
\[
 \alpha_i V(s)\subset V(s+1)\qquad (1\le i\le k).
\]
Multiplying each row by the $u(s)$ members of a basis of $V(s)$ therefore gives $u(s)$ rows whose entries all belong to $V(s+1)$. To keep the loss small after division by $u(s)$ in \eqref{eq:B.21}, we need $u(s+1)/u(s)$ close to one.
Given \(\eta>0\), choose an integer \(S\), depending only on \(k,\eta\), such that
\[
 (1+\eta)^S>\binom{S+k}{k}.
\]
If every successive dimension ratio for \(s=0,\ldots,S-1\) exceeded \(1+\eta\), multiplication would give a contradiction. Hence there is \(s<S\) such that
\[
 u:=u(s),\qquad w:=u(s+1),\qquad \frac wu\le1+\eta.
 \tag{B.9}\label{eq:B.13}
\]
Since $1$ is the monomial of degree zero, we can choose nested bases from the generating monomials,
\[
 1=b_1,\ldots,b_u\quad\text{and}\quad b_1,\ldots,b_w
\]
for \(V(s)\) and \(V(s+1)\), respectively. Their degrees and cardinalities have uniform bounds, so
\[
 \sum_{l=1}^wT_{b_l}\le C_{\rho,m,d_0,\eta}\mathcal H+O(\beta_\Omega).
 \tag{B.10}\label{eq:B.14}
\]
In particular, the multiplier of \(\mathcal H\) is independent of the coefficient functions.

\subsection{Common zeros before projective reduction}

Let $\Psi:=[\phi(g)]$, where $\phi(g):=(\phi_i(g))_{i=1}^\ell$. The monomial multipliers may have poles even at a common zero. We therefore estimate the minimum order of these coordinates before projective reduction. Formula \eqref{eq:signed-lift} keeps their contribution in the circular mean. At a point $z$ write
\[
 \delta_z:=\min\{\operatorname{ord}_z\mathcal F(g),\operatorname{ord}_z\mathcal G(g)\},
 \qquad \xi_z:=\min_i\operatorname{ord}_z\phi_i(g).
\]
The positive part $\delta_z^+$ is exactly the common zero order. Write $p_z:=\max_\alpha\operatorname{ord}_z^-U_\alpha$ and let $a_z$ be the sum of the pole orders of the coefficients of $\mathcal F,\mathcal G$. Since the two forms have degree $d_0$,
\[
 \delta_z^-\le d_0p_z+a_z.
 \tag{B.11}\label{eq:B.15}
\]
Each $\phi_i$ is one of these forms times a monomial of degree $m-d_0$. Consequently
\[
 \xi_z\ge\delta_z-(m-d_0)p_z\ge\delta_z^+-mp_z-a_z .
 \tag{B.12}\label{eq:B.16}
\]
Integrating the pole orders $p_z$ and $a_z$ costs at most $\mathcal E_U$ and $\mathcal H$, respectively. Thus \eqref{eq:signed-lift} gives
\[
 \begin{split}
  \langle\log\|\phi(g)\|\rangle
  &=T_\Psi+N(\xi;r)+O(\beta_\Omega)\\
  &\ge T_\Psi+N_{\gcd}(\mathcal F(g),\mathcal G(g))
                   -m\mathcal E_U-\mathcal H+O(\beta_\Omega).
 \end{split}
 \tag{B.13}\label{eq:B.17}
\]
In the opposite direction, the polynomial bound gives
\[
 \langle\log\|\phi(g)\|\rangle
 \le mT_g+\mathcal H+O(\beta_\Omega).
\]
Indeed, $|g^a|\le\|g\|^m$ for $|a|=m$, and $\nu_z(g)=-p_z\le0$ gives $\langle\log\|g\|\rangle\le T_g+O(\beta_\Omega)$ by \eqref{eq:signed-lift}. The sum of the coefficient proximities is at most $\mathcal H$. Dropping the nonnegative common-zero count in \eqref{eq:B.17} gives
\[
 T_\Psi\le mT_g+m\mathcal E_U+2\mathcal H+O(\beta_\Omega).
 \tag{B.14}\label{eq:B.18}
\]

We will need the full lower bound \eqref{eq:B.17} again when estimating the common zeros. Put $b:=(b_1,\ldots,b_w)$. To expand the relations $R_{I,a}$ in fixed coordinates, take the Segre product of $[b]$ and $\Psi$,
\[
 \widehat\Psi:=[b_l\phi_i(g)]_{\substack{1\le l\le w\\1\le i\le\ell}}.
\]
Applying \eqref{eq:A.21} to reduced lifts of the two curves gives
\[
 T_{\widehat\Psi}=T_\Psi+T_{[b]}=O_{\rm dep}(1+M_U+\mathcal H+\beta_\Omega).
 \tag{B.15}\label{eq:B.19}
\]
Here $b_1=1$, so \eqref{eq:A.20} and \eqref{eq:B.14} give $T_{[b]}\le C\mathcal H+O(\beta_\Omega)$. The last bound in \eqref{eq:B.19} follows from \eqref{eq:B.9}, \eqref{eq:B.18} and $\mathcal E_U\le 2\rho M_U+O(\beta_\Omega)$. By \eqref{eq:A.38} with $Y=M_U$ and $X=\mathcal H$, the logarithmic error for $\widehat\Psi$ is at most $\mathscr R_\Omega(S_U)+\mathcal H$.

\subsection{The monomial estimate when the expanded curve is degenerate}

If \(\widehat\Psi\) is linearly degenerate over \(\mathbb C\), there are constants \(\kappa_{li}\), not all zero, such that
\[
 P(X):=\sum_{l,i}\kappa_{li}b_l\phi_i(X),\qquad P(g)=0.
\]
Yet $P$ is nonzero as a homogeneous form. Otherwise, formal independence of the \(\phi_i\) over the meromorphic function field first gives \(\sum_l\kappa_{li}b_l=0\), and complex linear independence of the \(b_l\) then gives \(\kappa_{li}=0\) for all \(l,i\).

Dehomogenization at \(X_0=1\) is injective on homogeneous forms of fixed degree \(m\). We therefore obtain a nonzero polynomial relation of degree at most \(m\). Its coefficient height is at most \(C_{\rho,m,d_0,\eta}\mathcal H+O(\beta_\Omega)\), since the $\phi_i$ are monomial multiples of $\mathcal F,\mathcal G$ and \eqref{eq:B.14} controls the $b_l$. Fix a minimal subfamily of its evaluated terms that is linearly dependent over \(\mathbb C\) on \(\Omega\). By \eqref{eq:B.7} two exponents in this subfamily have a difference \(v\) satisfying
\[
 0\ne v\in\mathbb Z^\rho,\qquad |v|_1\le2m,\qquad
 T_{U^v}\le_{\mathrm{exc}}
 C_{\rho,m,d_0,\eta}(\mathcal H+\mathcal E_U)+\mathscr R_\Omega(S_U).
 \tag{B.16}\label{eq:B.20}
\]
This is \eqref{eq:B.4}. Henceforth assume that \(\widehat\Psi\) is linearly nondegenerate.

\subsection{The upper bound from fixed Cartan estimates}

Fix a quotient basis $I$. For $a\notin I$ and $1\le k\le u$, expand $b_kd_{ai}$ in the basis $b_1,\ldots,b_w$ of $V(s+1)$. The expansion gives a fixed linear form $\Lambda_{k,I,a}$ satisfying
\[
 \Lambda_{k,I,a}\bigl((b_lY_i)_{l,i}\bigr)
   =b_k\sum_i d_{ai}Y_i,\qquad
 \Lambda_{k,I,a}\bigl((b_l\phi_i(g))_{l,i}\bigr)=b_kR_{I,a}(g).
\]
These $u\ell$ forms are independent over $\mathbb C$. Indeed, a constant relation would give
\[
 \sum_{a\notin I}\left(\sum_{k=1}^u\gamma_{ka}b_k\right)(d_{ai})_i=0 .
\]
The rows are independent over $\mathcal M(\Omega)$, so each parenthesis vanishes. Independence of the $b_k$ over $\mathbb C$ gives $\gamma_{ka}=0$ for all $k,a$.

Complete each collection to a set $\widehat J(I)$ of $w\ell$ independent fixed forms. We take the pointwise maximum over all quotient bases before averaging, since the basis used for the lower bound will vary with the point. Put
\[
 W_m(z):=\frac1u\max_I\sum_{\Lambda\in\widehat J(I)}
               \lambda_\Lambda(\widehat\Psi(z)),\qquad
 \mathcal W(r):=\langle W_m\rangle .
\]
Apply \eqref{eq:A.22} to the finite union of the completed collections. Each $\widehat J(I)$ occurs among the independent subfamilies there. Dividing by $u$ gives
\[
 \mathcal W(r)
 \le_{\rm exc}\frac wu\ell T_\Psi+C\mathcal H+\mathscr R_\Omega(S_U).
 \tag{B.17}\label{eq:B.21}
\]
Indeed, the main term before division is $w\ell T_{\widehat\Psi}$. The equality $T_{\widehat\Psi}=T_\Psi+T_{[b]}$ in \eqref{eq:B.19} and the bound for $T_{[b]}$ retain the coefficient of $T_\Psi$ needed below. The coarser bound in that formula suffices only for the logarithmic error.

\subsection{Greedy quotient bases and the pointwise lower bound}

Each $R_{I,a}(g)$ is nonzero as a meromorphic function, since $b_1=1$ and the fixed form $\Lambda_{1,I,a}$ cannot vanish identically on $\widehat\Psi$. Work away from the zeros and poles of these evaluations, the members of $\mathscr C$, the $U_\alpha$, the $\phi_i(g)$ and the $b_l$. This discrete set does not affect circular means.

At such a point \(z\), order the degree-\(m\) monomials by increasing \(|g(z)^a|\), breaking ties in a fixed order. Select a monomial whenever its class in \(\mathscr P_m/I_m\) is independent over \(\mathcal M(\Omega)\) of the previously selected classes. The resulting quotient basis \(I=\mathcal I_z\) has \(\ell_0\) elements. The class of each skipped \(X^a\) lies in the span of the classes already selected. By uniqueness in the final basis, every \(X^\beta\) with \(c_{a\beta}\ne0\) precedes \(X^a\). Thus
\[
 |R_{I,a}(g)|\le\left(1+\sum_{\beta\in I}|c_{a\beta}|\right)|g^a|.
\]
For every quotient basis $I$, the fixed forms satisfy the identity
\[
 \begin{aligned}
 \lambda_{\Lambda_{k,I,a}}(\widehat\Psi)
   ={}&\log\|\phi(g)\|-\log|R_{I,a}(g)|\\
      &+\log\|b\|-\log|b_k|+\log\|\Lambda_{k,I,a}\|.
 \end{aligned}
\]
Here $\|b\|\ge|b_k|$ and the last term is a constant. Sum over $k$ and $a\notin I$ and divide by $u$. The forms added in completing $\widehat J(I)$ have nonnegative Weil functions. Taking $I=\mathcal I_z$ and using the bound for $|R_{I,a}(g)|$ yields
\[
 W_m(z)\ge\ell\log\|\phi(g)\|
        -\sum_{\substack{|a|=m\\a\notin\mathcal I_z}}\log|g^a|-R_m(z).
 \tag{B.18}\label{eq:B.22}
\]
We may take $R_m$ to be a fixed positive constant plus the sum of
$\log(1+\sum_{\beta\in I}|c_{a\beta}|)$ over all $I,a\notin I$.
Its mean is at most $C\mathcal H+O(\beta_\Omega)$ by \eqref{eq:B.12}.

To average the sum in \eqref{eq:B.22}, separate the terms chosen at \(z\) from the sum over all monomials,
\[
 -\sum_{\substack{|a|=m\\a\notin\mathcal I_z}}\log|g^a|
 =-\sum_{|a|=m}\log|g^a|+\sum_{a\in\mathcal I_z}\log|g^a|.
\]
The small values of $|g^\beta|$ that helped bound $|R_{I,a}(g)|$ can now give large negative contributions to the last sum. Only these $\ell_0$ terms require a proximity estimate. For the full sum, symmetry gives
\[
 \sum_{|a|=m}\log|g^a|=C_m\sum_{\alpha=1}^\rho\log|U_\alpha|,
 \qquad C_m:=\frac m{\rho+1}\binom{m+\rho}{\rho}.
\]
Signed Jensen's formula therefore yields
\[
 -\left\langle\sum_{|a|=m}\log|g^a|\right\rangle
 \ge-C_m\mathcal E_U+O(\beta_\Omega).
 \tag{B.19}\label{eq:B.23}
\]
The \(\ell_0\) indices in \(\mathcal I_z\) depend on the angle, so Jensen's formula cannot be applied to them separately. With \(\log^-t:=\max(0,-\log t)\), use the pointwise lower bound
\[
 \sum_{a\in\mathcal I_z}\log|g^a|
 \ge-\ell_0m\sum_\alpha\log^-|U_\alpha|.
\]
Taking the mean and using \eqref{eq:B.9} gives
\[
 \left\langle\sum_{a\in\mathcal I_z}\log|g^a|\right\rangle
 \ge -\ell_0m\sum_\alpha m(r,1/U_\alpha)
 \ge -\ell_0m\rho T_g+O(\beta_\Omega),
\]
since $m(r,1/U_\alpha)\le T_{U_\alpha}+O(\beta_\Omega)$. Substituting this and \eqref{eq:B.23} into the mean of \eqref{eq:B.22}, we now retain the common-zero count in \eqref{eq:B.17} and obtain
\[
 \begin{split}
 \mathcal W(r)\ge{}&
 \ell T_\Psi+\ell N_{\gcd}(\mathcal F(g),\mathcal G(g))
       -\ell_0m\rho T_g\\
 &-(\ell m+C_m)\mathcal E_U-C\mathcal H+O(\beta_\Omega).
 \end{split}
 \tag{B.20}\label{eq:B.24}
\]
For the full sum, \eqref{eq:B.23} uses the signed orders of the coordinates, while \eqref{eq:B.16} uses their pole orders. Both steps require control of multiplicities in this argument.

\subsection{Parameter choices and uniformity}

The coefficient of $T_\Psi$ in the upper bound \eqref{eq:B.21} is $(w/u)\ell$, whereas the lower bound \eqref{eq:B.24} contains $\ell T_\Psi$. Thus only $\vartheta\ell T_\Psi$ remains, where $\vartheta:=w/u-1\ge0$. Divide by $\ell$ and apply \eqref{eq:B.18} to obtain
\[
 \begin{split}
 N_{\gcd}(\mathcal F(g),\mathcal G(g))
 \le_{\mathrm{exc}}{}&
 \left(m\vartheta+\frac{\ell_0m\rho}{\ell}\right)T_g\\
 &+\left(m(1+\vartheta)+\frac{C_m}{\ell}\right)\mathcal E_U
       +C\mathcal H+\mathscr R_\Omega(S_U).
 \end{split}
 \tag{B.21}\label{eq:B.25}
\]
By \eqref{eq:B.9}, \(T_g\le\rho M_U+O(\beta_\Omega)\). To obtain the prescribed coefficient of \(M_U\), first choose \(m\geq2d_0\) by \eqref{eq:B.11}, then choose \(\eta>0\) and \(s\) by \eqref{eq:B.13}, so that
\[
 \frac{\ell_0m\rho^2}{\ell}<\frac{\varepsilon}{2},
 \qquad \rho m\vartheta\le\rho m\eta<\frac{\varepsilon}{2}.
\]
With these parameters fixed, the first line of \eqref{eq:B.25} is bounded by \(\varepsilon M_U+O(\beta_\Omega)\). Equation~\eqref{eq:B.10} controls the remaining coefficient heights. Since taking positive powers did not decrease the common zero orders, this proves \eqref{eq:B.3} for \(A(U),B(U)\). In the degenerate case the same choices give \eqref{eq:B.4} by \eqref{eq:B.20}.

Since \(d_0\le d^2\), the quotient bases, minors and expansion lengths have bounds depending only on \(\rho,d,\varepsilon\). This gives the asserted uniform \(C,L\). The boundary coefficient in \(O(\beta_\Omega)\) plays no role in the choices of \(m,\eta\).

\subsection{One variable, constant polynomials, and scalar rescaling}

If \(\rho=1\), the adjugate of the Sylvester matrix gives directly a B\'ezout identity
\[
 R(X)A(X)+S(X)B(X)=\operatorname{Res}(A,B)\ne0,
 \qquad \deg R,\deg S\le d-1.
\]
The resultant and the coefficients of \(R,S\) are bounded-degree polynomials in the original coefficients. Their characteristics have sum at most
\(C_d(\mathfrak h(A)+\mathfrak h(B))+O(\beta_\Omega)\).
At a common zero of \(A(U),B(U)\), let \(\nu\) be the minimum of their positive vanishing orders. Evaluating the identity pointwise gives
\[
 \nu\le \operatorname{ord}^+\operatorname{Res}(A,B)
       +(d-1)\operatorname{ord}^-U
       +\sum_{c\text{ a nonzero coefficient of }R,S}\operatorname{ord}^-c.
\]
Integration yields
\[
 N_{\gcd}(A(U),B(U))
 \le C_d\bigl(\mathfrak h(A)+\mathfrak h(B)+\mathcal E_U\bigr)+O(\beta_\Omega),
 \tag{B.22}\label{eq:B.26}
\]
which gives \eqref{eq:B.3}. An identically zero evaluation gives \eqref{eq:B.4} by the Laurent relation above.

If one polynomial is a nonzero meromorphic scalar $a$, its common-zero count with any nonzero evaluation is at most $N_a(0)\le T_a+O(\beta_\Omega)$.

A common-zero bound for the normalized polynomials also gives one for the original pair. Suppose \(A=aA_0\), \(B=bB_0\), where \(a,b\) are chosen nonzero coefficients. The pointwise inequality for positive orders gives
\[
 N_{\gcd}(A(U),B(U))
 \le N_{\gcd}(A_0(U),B_0(U))+N_a(0)+N_b(0).
 \tag{B.23}\label{eq:B.27}
\]
Summing \(T_{c/a}\le T_c+T_a+O(\beta_\Omega)\) and the analogous bounds for \(b\) over at most \(\binom{\rho+d}{d}\) coefficients per polynomial gives \(\mathfrak h(A_0)+\mathfrak h(B_0)\le C_{\rho,d}(\mathfrak h(A)+\mathfrak h(B))+O(\beta_\Omega)\). The two additional full counts in \eqref{eq:B.27} satisfy the same bound, and the monomial alternative retains the same type of estimate. Projective coefficient heights alone would miss the zeros of a common scalar factor in the original evaluations.

\section*{Declarations}

\noindent\textbf{Funding.}
This work was supported by the National Natural Science Foundation of China (Grant No.~12571090).\par

\noindent\textbf{Competing interests.}
No competing interests.\par

\noindent\textbf{Data and code availability.}
No data.\par

\noindent\textbf{AI Declaration.}
The authors used ChatGPT (OpenAI) to assist with literature checks 
and refinement of the exposition. The authors reviewed and verified
the resulting arguments and text and take full responsibility
for the content of the manuscript.\par


\begin{thebibliography}{99}

\bibitem{AB2019}
A. Altavilla and C. Bisi,
\emph{Log-biharmonicity and a Jensen formula in the space of quaternions},
Ann. Acad. Sci. Fenn. Math. \textbf{44} (2019), no.~2, 805--839.
\href{https://doi.org/10.5186/aasfm.2019.4447}{doi:10.5186/aasfm.2019.4447}.

\bibitem{Ammar2026}
M. Ammar,
\emph{Quaternionic Nevanlinna functions}, preprint,
\href{https://arxiv.org/abs/2603.19332v1}{arXiv:2603.19332v1} (2026).

\bibitem{BW2020}
C. Bisi and J. Winkelmann,
\emph{On a quaternionic Picard theorem},
Proc. Amer. Math. Soc. Ser. B \textbf{7} (2020), 106--117.
\href{https://doi.org/10.1090/bproc/54}{doi:10.1090/bproc/54}.

\bibitem{BW2021}
C. Bisi and J. Winkelmann,
\emph{The harmonicity of slice regular functions},
J. Geom. Anal. \textbf{31} (2021), no.~8, 7773--7811.
\href{https://doi.org/10.1007/s12220-020-00551-7}{doi:10.1007/s12220-020-00551-7}.

\bibitem{Cartan1933}
H. Cartan,
\emph{Sur les z\'eros des combinaisons lin\'eaires de $p$ fonctions holomorphes donn\'ees},
Mathematica (Cluj) \textbf{7} (1933), 5--31.
\href{https://dspace.bcu-iasi.ro/handle/123456789/43889}{Digitized volumes 7--8}.

\bibitem{CGSS2009}
F. Colombo, G. Gentili, I. Sabadini, and D. C. Struppa,
\emph{Extension results for slice regular functions of a quaternionic variable},
Adv. Math. \textbf{222} (2009), no.~5, 1793--1808.
\href{https://doi.org/10.1016/j.aim.2009.06.015}{doi:10.1016/j.aim.2009.06.015}.

\bibitem{CLZ2022}
P. Corvaja, A. Levin, and U. Zannier,
\emph{Intersections in subvarieties of $\mathbb G_{\mathrm m}^{\ell}$ and
applications to lacunary polynomials},
Trans. Amer. Math. Soc. \textbf{375} (2022), no.~1, 71--86.
\href{https://doi.org/10.1090/tran/8470}{doi:10.1090/tran/8470}.

\bibitem{GS2007}
G. Gentili and D. C. Struppa,
\emph{A new theory of regular functions of a quaternionic variable},
Adv. Math. \textbf{216} (2007), no.~1, 279--301.
\href{https://doi.org/10.1016/j.aim.2007.05.010}{doi:10.1016/j.aim.2007.05.010}.

\bibitem{GP2011}
R. Ghiloni and A. Perotti,
\emph{Slice regular functions on real alternative algebras},
Adv. Math. \textbf{226} (2011), no.~2, 1662--1691.
\href{https://doi.org/10.1016/j.aim.2010.08.015}{doi:10.1016/j.aim.2010.08.015}.

\bibitem{GPS2020}
R. Ghiloni, A. Perotti, and C. Stoppato,
\emph{Division algebras of slice functions},
Proc. Roy. Soc. Edinburgh Sect. A \textbf{150} (2020), no.~4, 2055--2082.
\href{https://doi.org/10.1017/prm.2019.13}{doi:10.1017/prm.2019.13}.

\bibitem{GSWRoots2021}
J. Guo, C.-L. Sun, and J. T.-Y. Wang,
\emph{On the $d$th roots of exponential polynomials and related problems
arising from the Green--Griffiths--Lang conjecture},
J. Geom. Anal. \textbf{31} (2021), no.~5, 5201--5218.
\href{https://doi.org/10.1007/s12220-020-00475-2}{doi:10.1007/s12220-020-00475-2}.

\bibitem{GSW2021}
J. Guo, C.-L. Sun, and J. T.-Y. Wang,
\emph{A truncated second main theorem for algebraic tori with moving targets and applications},
J. Lond. Math. Soc. (2) \textbf{106} (2022), no.~4, 3670--3686.
\href{https://doi.org/10.1112/jlms.12670}{doi:10.1112/jlms.12670}.

\bibitem{GW2024}
J. Guo and J. T.-Y. Wang,
\emph{A complex case of Vojta's general abc conjecture and cases of
Campana's orbifold conjecture},
Trans. Amer. Math. Soc. \textbf{377} (2024), no.~7, 4961--4991.
\href{https://doi.org/10.1090/tran/9175}{doi:10.1090/tran/9175}.

\bibitem{HL2026}
P.-C. Hu and Y. Luan,
\emph{Quaternionic value distribution theory and logarithmic derivatives}, preprint,
\href{https://arxiv.org/abs/2612.00993v1}{arXiv:2612.00993v1} (2026).

\bibitem{LW2020}
A. Levin and J. T.-Y. Wang,
\emph{Greatest common divisors of analytic functions and Nevanlinna theory on algebraic tori},
J. Reine Angew. Math. \textbf{767} (2020), 77--107.
\href{https://doi.org/10.1515/crelle-2019-0033}{doi:10.1515/crelle-2019-0033}.

\bibitem{Mongodi2018}
S. Mongodi,
\emph{Holomorphicity of slice-regular functions},
Complex Anal. Oper. Theory \textbf{14} (2020), no.~3, Paper No.~37.
\href{https://doi.org/10.1007/s11785-020-00996-2}{doi:10.1007/s11785-020-00996-2}.

\bibitem{Noguchi1981}
J. Noguchi,
\emph{Lemma on logarithmic derivatives and holomorphic curves in algebraic varieties},
Nagoya Math. J. \textbf{83} (1981), 213--233.
\href{https://doi.org/10.1017/S0027763000019504}{doi:10.1017/S0027763000019504}.

\bibitem{Noguchi1998}
J. Noguchi,
\emph{On holomorphic curves in semi-Abelian varieties},
Math. Z. \textbf{228} (1998), no.~4, 713--721.
\href{https://doi.org/10.1007/PL00004640}{doi:10.1007/PL00004640}.

\bibitem{Noguchi2024}
J. Noguchi,
\emph{Analytic Ax--Schanuel for semi-abelian varieties and Nevanlinna theory},
J. Math. Soc. Japan \textbf{76} (2024), no.~1, 1--22.
\href{https://doi.org/10.2969/jmsj/89588958}{doi:10.2969/jmsj/89588958}.

\bibitem{NWY2008}
J. Noguchi, J. Winkelmann, and K. Yamanoi,
\emph{The second main theorem for holomorphic curves into semiabelian
varieties II},
Forum Math. \textbf{20} (2008), no.~3, 469--503.
\href{https://doi.org/10.1515/FORUM.2008.024}{doi:10.1515/FORUM.2008.024}.

\bibitem{Perotti2020}
A. Perotti,
\emph{A four dimensional Jensen formula},
Riv. Mat. Univ. Parma (N.S.) \textbf{11} (2020), no.~1, 139--152.
\href{https://www.rivmat.unipr.it/vols/2020-11-1/07-perotti.html}{Journal article}.

\bibitem{Quang2012}
S. D. Quang,
\emph{Nevanlinna theory for holomorphic curves from punctured disks
into semi-Abelian varieties},
Internat. J. Math. \textbf{23} (2012), no.~5, 1250050, 12~pp.
\href{https://doi.org/10.1142/S0129167X12500504}{doi:10.1142/S0129167X12500504}.

\bibitem{Quang2022}
S. D. Quang,
\emph{Nevanlinna theory for holomophic curves from annuli
into semi-Abelian varieties},
Math. Slovaca \textbf{72} (2022), no.~2, 367--378.
\href{https://doi.org/10.1515/ms-2022-0025}{doi:10.1515/ms-2022-0025}.

\bibitem{RZ2026}
G. Ren and X. Zhao,
\emph{The four-point Picard theorem for quaternionic slice regular functions}, preprint,
\href{https://arxiv.org/abs/2606.08651v2}{arXiv:2606.08651v2} (2026).

\bibitem{Ru1997}
M. Ru,
\emph{On a general form of the second main theorem},
Trans. Amer. Math. Soc. \textbf{349} (1997), no.~12, 5093--5105.
\href{https://doi.org/10.1090/S0002-9947-97-01913-2}{doi:10.1090/S0002-9947-97-01913-2}.

\bibitem{Ru2001}
M. Ru,
\emph{Nevanlinna Theory and Its Relation to Diophantine Approximation},
World Scientific Publishing Co., River Edge, NJ, 2001.
\href{https://doi.org/10.1142/4508}{doi:10.1142/4508}.

\bibitem{RW2026}
M. Ru and J. T.-Y. Wang,
\emph{Vojta's abc conjecture for entire curves in toric varieties highly
ramified over the boundary},
J. Reine Angew. Math. \textbf{834} (2026), 93--130.
\href{https://doi.org/10.1515/crelle-2026-0020}{doi:10.1515/crelle-2026-0020}.

\bibitem{Stoppato2012}
C. Stoppato,
\emph{Singularities of slice regular functions},
Math. Nachr. \textbf{285} (2012), no.~10, 1274--1293.
\href{https://doi.org/10.1002/mana.201100082}{doi:10.1002/mana.201100082}.

\bibitem{Vlacci2011}
F. Vlacci,
\emph{The argument principle for quaternionic slice regular functions},
Michigan Math. J. \textbf{60} (2011), no.~1, 67--77.
\href{https://doi.org/10.1307/mmj/1301586304}{doi:10.1307/mmj/1301586304}.

\bibitem{Vojta1997}
P. Vojta,
\emph{On Cartan's theorem and Cartan's conjecture},
Amer. J. Math. \textbf{119} (1997), no.~1, 1--17.
\href{https://doi.org/10.1353/ajm.1997.0009}{doi:10.1353/ajm.1997.0009}.

\end{thebibliography}
\end{document}